\documentclass[12pt,a4paper]{article}
\usepackage[T1]{fontenc}
\usepackage[utf8]{inputenc}
\usepackage{mathrsfs, tikz-cd}
\usepackage[margin=10pt,font=small,labelfont=bf, labelsep=period]{caption}
\usepackage{geometry} 
\usepackage[active]{srcltx}
\usepackage{cite}

\usepackage{titlesec}
\titlespacing*{\section}
{0pt}{2.9ex plus .5ex minus .2ex}{1.5ex}
\titlespacing*{\subsection}
{0pt}{2.4ex plus .5ex minus .2ex}{1.1ex}
\titlespacing*{\subsubsection}
{0pt}{1.9ex plus .5ex minus .2ex}{.9ex}
\usepackage[colorlinks=true,linkcolor=red,citecolor=green,urlcolor=blue]{hyperref}
\usepackage{mathrsfs}
\usepackage{amsmath,amssymb,amsthm,mathtools,array}
\newcommand{\cop}{\vartriangleright}
\newcommand{\bop}{\vartriangleleft}
\newcommand{\Reg}{\mathrm{Reg}}
\newcommand{\ran}{{\mathsf{r}}}
\newcommand{\dom}{{\mathsf{d}}}
\newcommand{\Q}{{\mathcal{Q}}}
\newcommand{\Cay}{\operatorname{Cay}}
\newcommand{\Dis}{\operatorname{Dis}}
\newcommand{\Inv}{\operatorname{Inv}}
\newcommand{\GDigr}{\operatorname{GDigr}}
\newtheorem{theorem}{Theorem}[section]
\newtheorem{proposition}[theorem]{Proposition}
\newtheorem{lemma}[theorem]{Lemma}
\newtheorem{corollary}[theorem]{Corollary}
\theoremstyle{definition}
\newtheorem{definition}[theorem]{Definition}
\newtheorem{example}[theorem]{Example}
\theoremstyle{remark}
\newtheorem{remark}[theorem]{Remark}
\usetikzlibrary{arrows.meta}
\usepackage{needspace}

\usepackage{enumitem}
\setlist[enumerate]{
itemsep=2pt,
topsep=3pt,
parsep=0pt,
label=(\arabic*)
}
\setlist[itemize]{
itemsep=2pt,
topsep=3pt,
parsep=0pt,
partopsep=0pt
}

\usepackage{xcolor}
\allowdisplaybreaks

\title{On disemigroups}
\date{}

\author{Ganna Kudryavtseva\thanks{The author was partially supported by ARIS grants P1-0288 and J1-60025.}\\[4pt]
{\small\itshape

\begin{tabular}{c}
Faculty of Mathematics and Physics, University of Ljubljana,\\
Jadranska ulica 19, 1000 Ljubljana, Slovenia, and\\
Institute of Mathematics, Physics and Mechanics\\
Jadranska ulica 19, 1000 Ljubljana, Slovenia\\[2pt]
\textup{\texttt{ganna.kudryavtseva@fmf.uni-lj.si}}
\end{tabular}}}

\begin{document}
\setlength{\abovedisplayskip}{7pt plus 3pt minus 3pt}
\setlength{\belowdisplayskip}{7pt plus 2pt minus 2pt}
\setlength{\abovedisplayshortskip}{3pt plus 1pt}
\setlength{\belowdisplayshortskip}{4pt plus 2pt minus 2pt}
\maketitle
\begin{abstract}
\begingroup
\renewcommand{\baselinestretch}{0.9}\selectfont
Disemigroups are algebraic objects generalizing semigroups in that the multiplication operation of semigroups is split into a pair of associative and interrelated operations, called the left and right directional multiplications. Originating in Loday's theory of associative dialgebras, disemigroups have been studied for more than two decades.

The present paper pursues the development of the structural theory of disemigroups by extending some fundamental notions and results of semigroup theory to their setting. We show that disemigroups admit natural structural results on  Green's relations, regular ${\mathcal D}$-classes, maximal subgroups and maximal generalized subdigroups, refining the corresponding well-established results for semigroups.

We apply the developed theory to introduce inverse disemigroups, which suitably gene\-ra\-li\-ze inverse semigroups.  We  show that they form a variety of algebras and that free inverse disemigroups possess geometric models based on birooted Munn trees with one edge marked. We also  show that inverse disemigroups provide left--right symmetric algebraic counterparts of  left \'etale actions of inverse semigroups, demonstrating that inverse disemigroups are not merely interesting on their own but also arise naturally in inverse semigroup theory.
\par
\endgroup
\end{abstract}

\tableofcontents
\section{Introduction}
\subsection{Motivation and purpose}
Disemigroups are generalizations of semigroups equipped with two associative interrelated multiplication operations, $\bop$ and $\cop$, called {\em directional multiplications}, which together generalize semigroup multiplication. They were introduced by Loday \cite{Loday01}\footnote{Loday~\cite{Loday01} termed these algebras {\em dimonoids}, in accordance with the French convention, as explained by Smith~\cite[Section~1.3]{Smith22}. Since these algebras generalize semigroups rather than monoids, we follow Kinyon~\cite{Kinyon07} and Smith~\cite{Smith22} in calling them {\em disemigroups}, and reserve the term {\em dimonoid} for a disemigroup equipped with a distinguished bar-unit, see Section \ref{subs:digroups}.} and are non-linear analogues of  associative dialgebras, which play for Leibniz algebras a role similar to that of associative algebras for Lie algebras.

To motivate the definition of a disemigroup, we recall that a {\em Leibniz algebra}\footnote{Leibniz algebras are also known as {\em Loday algebras}.} is a vector
space $V$ equipped with a bilinear  operation
$[-,-]\colon V\times V\to V$, called the {\em Leibniz bracket}, that satisfies the Leibniz identity
$$
[[x,y],z]=[[x,z],y]+[x,[y,z]].
$$
In the presence of skew commutativity, this identity is  equivalent to the Jacobi identity, so one can view Leibniz algebras as non-skew-commutative generalizations of Lie algebras.
They arise naturally and play a significant role in several areas of
mathematics and mathematical physics, see, e.g., \cite{DW15,KS04, KS13,KS20,KW01}.
The two directional multiplications $\bop$ and $\cop$ of an associative dialgebra define a
Leibniz bracket by $[x,y]=x\bop y-y\cop x$.
Moreover, every Leibniz algebra admits a universal
enveloping associative dialgebra, generalizing the universal enveloping associative algebra of a Lie algebra. The theory of associative dialgebras  is being developed in various directions,
including cohomology, deformations,  extensions, and connections with Yang--Baxter equations,
see, for example, \cite{FLOV05,  MM04,FM09,BCL10,MG13,Mainellis22}.

In his seminal article~\cite{Loday01}, Loday
gave several motivating examples of disemigroups and described the rules for working with disemigroup terms and the structure of free disemigroups. Since then, the theory of disemigroups has been developed by many authors, notably by A.~V.~Zhuchok, Y.~V.~Zhuchok and their collaborators, see, e.g.,~\cite{Zhuchok11,Zhuchok15,Zhuchok17,ZG17,YZhuchok14,YZhuchok24,ZhZh16}.
A fundamental work by Smith~\cite{Smith16} developed a  general universal-algebraic framework
for splitting operations in algebras, which led to directional
algebras, with disemigroups arising as directional analogues
of semigroups, see also Smith's further work~\cite{Smith22}, which provides Cayley-type
representation theorems for some directional algebras, as well as
splitting of Hopf algebra operations in monoidal
categories.
Digroups and generalized digroups have also received quite some attention in the literature, see, e.g., \cite{Liu03,Liu04, Kinyon07,SVWT16,AS26,F06,ZPZ24}, mainly motivated by their role in the search for a generalization of the notion of a group such that Leibniz algebras are the corresponding
tangent algebra structures (see Kinyon \cite{Kinyon07}).
More recently, generalized digroups were used to construct
solutions of the Yang--Baxter equation~\cite{AS26}.

Despite all the activity and developments in the theory of disemigroups since their introduction by Loday \cite{Loday01}, many fundamental notions and results of semigroup theory have not yet been extended to their setting. The aim of the present paper is to initiate filling in this gap by extending some classical ingredients of semigroup theory, such as Green’s relations, regularity, and the basics of inverse semigroup theory, including the geometric model of free objects, to the setting of disemigroups, and also to show that inverse disemigroups arise naturally as left--right symmetric algebraic counterparts of left \'etale actions of inverse semigroups.

\subsection{Structure and main results}
Besides this introduction, the paper consists of seven sections. Section ~\ref{s:preliminaries} contains the preliminaries and also establishes the main terminology used throughout the paper. In Section~3 we construct the universal enveloping disemigroups of a semigroup and discuss the semigroup reflection $\Q(S)$ of a disemigroup $S$. Section \ref{s:relating} concerns, for a disemigroup $(S;\bop, \cop)$, the relationship between Green's relations on the semigroups $(S;\bop)$, $(S;\cop)$ and $\Q(S)$.

In Section~\ref{s:Green} we develop a theory of Green's relations on a disemigroup, which involves both of the operations $\bop$ and $\cop$. Since a disemigroup $S$ is naturally an $(S;\cop)$--$(S;\bop)$ biact, we employ the notion of Green's relations for semigroup biacts \cite{KKM_book, Mary19} and  define ${\mathcal L} ={\mathcal L}^{\cop}$ and ${\mathcal R} = {\mathcal R}^{\bop}$. It  follows from \cite{KKM_book} and is easy to see that these relations commute, which is the key property required, along with the underlying algebraic structure of $S$, to develop the theory of Green's relations for $S$, akin to the theory of Green's relations available for semigroups. Among other results, we show that maximal subgroups of a disemigroup, which we define as maximal subdisemigroups on which $\bop$ and
$\cop$ coincide and which are groups, are precisely the ${\mathcal H}$-classes containing {\em idempotents} (that is, elements which are idempotent for both of the operations $\bop$ and $\cop$), see Theorem \ref{thm:max_subgroups}.  We also  show that the regular parts of the inverse images under the natural projection $\pi\colon S\to \Q(S)$ of the ${\mathcal H}$-classes of the semigroup $\Q(S)$ containing idempotents are precisely the maximal generalized subdigroups of $S$, see Theorem \ref{thm:subdigroups}. For an idempotent $e$, we thus prove that
\begin{itemize}
\item  $L_e^{\cop} \cap R_e^{\bop}$ is the maximal subgroup with the identity $e$,
\item $L_e^{\bop} \cap R_e^{\cop}$ is a maximal generalized subdigroup with a bar-unit $e$ 
\end{itemize}
and, moreover, all maximal subgroups and all maximal generalized subdigroups so arise.  While the isomorphism classes of maximal subgroups of $(S;\bop)$ and $(S;\cop)$ always coincide, for every group $G$ and every  subgroup
$K$ of $G$  there is a disemigroup $S$ such that $G$ appears as a maximal subgroup of $(S;\bop)$ and $K$ as a maximal subgroup of $S$ with the same identity element, see Example~\ref{ex:groups}.

In Section \ref{s:reg_inv} we introduce and study regular and inverse disemigroups. We define a {\em regular disemigroup} as one in which every element is regular, which is equivalent to requiring that every element has a strong inverse, where a strong inverse $b$ of an element $a$ is defined as an inverse of $a$ in both of the semigroups $(S;\bop)$ and $(S;\cop)$ such that the equality $a\bop b=a\cop b$ holds. An {\em inverse disemigroup} is then defined by the requirement that any element has a unique strong inverse. We further establish a number of properties of inverse disemigroups extending and refining familiar properties of inverse semigroups. In particular, a disemigroup is inverse if and only if each of its ${\mathcal L}$-classes and ${{\mathcal R}}$-classes contains a unique idempotent (see Theorem \ref{thm:inverse_char1}). The important fact that idempotents of inverse semigroups commute extends to the identity $e\bop f = f\cop e$ for idempotents of an inverse disemigroup (see Theorem \ref{thm:idem_commute}). The operation $a\mapsto a^{-1}$ of taking the strong inverse
of an element $a$ has the properties that $(a^{-1})^{-1}=a$ and $(a\bop b)^{-1}=b^{-1}\cop a^{-1}$ for all $a,b\in S$
(see Theorem \ref{thm:variety} and Proposition~\ref{prop:id_di_inv}), thus being a {\em di-involution}. Furthermore, inverse disemigroups form a variety of algebras in the signature $(\bop,\cop,^{-1})$, as is shown in Theorem \ref{thm:variety}, and, moreover, generalized digroups form a subvariety of this variety, see Corollary~\ref{cor:gd_variety}.

Section \ref{s:free} provides geometric models of the free $X$-generated inverse disemigroup $FID(X)$ and the free $X$-generated generalized digroup $FGD(X)$, see Theorems~\ref{thm:fid} and~\ref{thm:fgd}. The elements of our model $\Dis(X)$ of $FID(X)$ are triples $(\Gamma, g,e)$ where $\Gamma$ is a finite connected subgraph of the Cayley graph of the free group $FG(X)$ containing the origin and at least one edge, $g$ is a vertex of $\Gamma$ and $e$ is a positive edge of $\Gamma$. We view $g$ and $e$ as a marked vertex and a marked edge of $\Gamma$. The map $(\Gamma, g,e) \mapsto (\Gamma, g)$, which removes the mark from the edge $e$, is a canonical quotient map from $\Dis(X)$ to the geometric model $\Inv(X)$ of the free inverse semigroup $FIS(X)$. This nicely parallels the canonical quotient map from the free $X$-generated disemigroup $FD(X)$ (described by Loday in \cite{Loday01})  to the free semigroup $X^+$, which removes the mark from the letter $x_i$ in a marked word $x_1\cdots x_{i-1}\widehat{x_i}x_{i+1}\cdots x_n$ by sending it to the word $x_1\cdots x_n$. Furthermore, the map $(\Gamma, g,e) \mapsto (g, e)$ forgetting the graph $\Gamma$ and retaining $g$ and $e$ is the canonical map from $\Dis(X)$ to the geometric model $\GDigr(X)$ of the free generalized digroup $FGD(X)$,  which was described in \cite{RSV19} using a different approach. 

Finally, Section \ref{s:classifying} connects  inverse disemigroups with the theory of  \'etale actions of inverse semigroups. It was proved by Lawson and the author in \cite{KL15} that the category ${\mathcal B}(S)$ of \'etale actions of an inverse semigroup $S$, known as the {\em classifying topos} of $S$, is equivalent to the category of right generalized inverse $*$-semigroups \'etale over $S$ (for their definition, see Section~\ref{subs:classifying_topos}). The operation $^*$ on a right generalized inverse $*$-semigroup $T$ \'etale over an inverse semigroup $S$ is natural, since it encodes an \'etale action of $S$. However, if $T$ is not inverse, this operation fails to be an involution and one of the axioms, $(ab)^* = b^*(abb^*)^*$, may look somewhat ad hoc, so the question remained whether and in which sense this operation could be regarded as a generalization of an involution. As we show in Proposition \ref{prop:dis24n1}, starting from a right generalized inverse $*$-semigroup $(S;\cop, ^*)$ and defining $a\bop b = (b^*\cop a^*)^*$ makes $(S; \bop, \cop, ^*)$ an inverse disemigroup, and conversely, if  $(S; \bop, \cop, ^*)$ is an inverse disemigroup then $(S; \cop,  ^*)$ is a right generalized inverse $*$-semigroup, see Proposition~\ref{prop:dis24n}. This yields term equivalence of the varieties of inverse disemigroups and right generalized inverse $*$-semigroups and shows that the operation $^*$ on a right generalized inverse $*$-semigroup becomes a di-involution after extending its signature to that of an inverse disemigroup, answering the question above. As a consequence, Corollary \ref{cor:topos} shows that, for an inverse semigroup $S$, the classifying topos ${\mathcal B}(S)$ is equivalent to the category of inverse disemigroups \'etale over $S$, which yields a new characterization of Morita equivalence of inverse semigroups, in terms of inverse disemigroups, see Corollary \ref{cor:morita}.

\section{Preliminaries}\label{s:preliminaries}
\subsection{Disemigroups and undirected disemigroups}
We start by introducing our main objects -- disemigroups.
\begin{definition} (Disemigroups)
A \emph{disemigroup} is a nonempty set $S$ equipped with two associative binary operations
$\bop$ and $\cop$, called the {\em left} and {\em right directional multiplications}, such that the following identities hold:
\begin{itemize}
\item[(D1)] $x\bop(y\bop z) =x\bop(y\cop z)$,
\item[(D2)] $(x\bop y)\cop z =(x\cop y)\cop z$,
\item[(D3)] $(x\cop y)\bop z =x\cop(y\bop z)$.
\end{itemize}
\end{definition}

Following Loday \cite{Loday01} and Smith \cite{Smith22}, we say that in the products $x\bop y$ and $y\cop x$ the element $y$ stands on the {\em bar side} and the element $x$ stands on the {\em pointer side}. Axioms (D1) and (D2) are called the {\em bar side irrelevance} identities, whereas (D3) is called the {\em inside associativity} identity. Axiom (D1) says that the value of the product $x\bop (y \star z)$, where $\star\in\{\bop,\cop\}$, does not depend on the choice of $\star$ in the expression $y\star z$ that appears on the bar side of $x$. Axiom (D2) is interpreted dually. The inside associativity identity says that there is an associativity-type rule  when the operation symbols $\cop$ and $\bop$ both point inside. This interpretation of the identities (D1)--(D3) makes calculations with disemigroups easy to perform and follow.

The semigroups $(S; \bop)$ and $(S; \cop)$ will be called the {\em semigroup reducts} of a disemigroup $(S; \bop,\cop)$.
A {\em morphism} of disemigroups is a map which respects their signature. We will sometimes refer to such morphisms as $(\bop,\cop)$-{\em morphisms}. 

It is immediate from the definition that disemigroups form a variety of algebras in the signature $(\bop,\cop)$ of type $(2,2)$. Any semigroup $(S;\,\cdot)$  gives rise to a disemigroup $(S;\,\cdot,\cdot)$ called an {\em undirected disemigroup} or an {\em iterated semigroup} \cite{Smith22}.

If $(S; \bop, \cop)$ is a disemigroup, then $(S; \bop', \cop')$, where $x\bop' y=y\cop x$ and $x\cop' y=y\bop x$, is also a disemigroup called the {\em opposite disemigroup} of $S$ \cite[Section 1.4]{Loday01}, which we denote by $S^{op}$. Clearly, we have $(S^{op})^{op} = S$.  If we have proved some property of  disemigroups, then applying this property to the opposite disemigroup $S^{op}$ of a disemigroup $S$, we obtain the {\em dual property} of $S$. 

It is known \cite[Example 1.3(a)]{Loday01} and easy to check that if a disemigroup has an identity element, $1$, for both of the operations $\bop$ and $\cop$, then these operations necessarily coincide. 

\subsection{Free disemigroups}\label{subs:free_disem} Let $X$ be a nonempty set. Loday \cite{Loday01} showed that every element of the free $X$-generated disemigroup $FD(X)$  can be uniquely written as
\begin{equation}\label{eq:l1}
x_1\cop\cdots\cop x_{i-1}\cop
x_i\bop x_{i+1}\bop\cdots\bop x_n,
\end{equation}
where $i\in \{1,\dots, n\}$ and $x_1,\dots, x_n\in X$, and such a product is independent of the order of performing  operations, so that it can be written without brackets. The term \eqref{eq:l1} can be alternatively written as
\begin{equation*}
x_1 \cdots x_{i-1}\hat{x_i}x_{i+1} \cdots x_n,
\end{equation*}
with the convention that the operation $\cop$ is applied before the factor $x_i$, called the {\em marked factor}, and the operation $\bop$ after it. It follows that elements of $FD(X)$ can be identified with  {\em marked words}, that is, with pairs $(w,i)$ where $w$ is an element of the free $X$-generated semigroup $X^+$ and $i\in \{1,\dots,|w|\}$, with $|w|$ standing for the length of $w$. 
The operations on $FD(X)$ are given by
$$
(w,i)\bop (v,j) = (wv, i) \quad {\text{and}} \quad (w,i)\cop (v,j) = (wv, |w|+j).
$$
These rules are easy to memorize:  we concatenate $w$ and $v$ and keep the mark of the first or the second factor in accordance with the directions in which $\bop$ and $\cop$ point.

Note, however, that expressions which are not in normal form \eqref{eq:l1} can be sensitive to the order of performing the operations. For example, if $a,b,c\in X$ then $u=(a\bop b)\cop c$ and $v=a\bop (b\cop c)$ are distinct elements of  $FD(X)$. Indeed, the normal form of $u$ is $a\cop b\cop c$, while the normal form of $v$ is $a\bop b\bop c$. For an elegant algorithm that allows one to rewrite any element of $FD(X)$  to the normal form \eqref{eq:l1}, see Loday \cite{Loday01}. 

\subsection{Dimonoids, digroups and generalized digroups}\label{subs:digroups}
In this subsection we recall definitions and known facts on digroups and generalized digroups.

\begin{definition} (Bar-units) An element $e$ of a disemigroup $S$ is called a {\em bar-unit} if
$a\bop e=a=e\cop a$ for all $a\in S$.
\end{definition}
By definition, a bar-unit behaves like a unit if it appears on the bar side of a product \cite[Section 1.2]{Loday01}. A disemigroup can have several bar-units, see Example \ref{eq:gen_digroup} below. 

\begin{definition}\label{def:digroups} (Dimonoids, digroups and generalized digroups)
If $S$ is a disemigroup and $e\in S$ is a bar-unit, then the pair $(S;e)$ will be called a {\em dimonoid}. 
A  dimonoid $(S;e)$ is called a {\em digroup} \cite{Kinyon07} if
for every $a\in S$ there is  $b\in S$, called an {\em inverse of} $a$ {\em relative to} $e$, satisfying
$$
b\bop a=e=a\cop b.
$$

A disemigroup $S$ is called a {\em generalized digroup} \cite{SVWT16} if it has at least one bar-unit and for every
bar-unit $e$ and every $a\in S$ there exist (necessarily unique) 
$I_e(a),J_e(a)\in S$, called a {\em left $\bop$-inverse} of $a$ and a {\em right $\cop$-inverse} of $a$, satisfying
$$
I_e(a)\bop a=e=a\cop J_e(a).
$$
\end{definition}

Generalized digroups are precisely the disemigroup reducts of {\em grues} with a nonempty set of bar-units in the terminology
of Smith \cite[Remark~2.9]{Smith22}. It is shown in \cite[Proposition 2]{ZPZ24} that generalized digroups do not form a variety of algebras in the signature $(\bop,\cop)$. However, we  establish in Section~\ref{subs:varieties} that they do form a variety of algebras in the extended signature $(\bop,\cop,^{-1})$, see Corollary \ref{cor:gd_variety}.

It is easy to show (or see \cite[Proposition~1.1]{Liu04}) that in the definition of a generalized digroup it suffices to require the existence of a left $\bop$-inverse and a right $\cop$-inverse relative to only one bar-unit. 

The following example describes the structure of generalized digroups and digroups.

\begin{example}\label{eq:gen_digroup}
Let $G$ be a group and $I$ a nonempty left $G$-set.
One can show that the set $S=I\times G$, together with the operations
$$
(i,g)\cop(j,h)=(g\cdot j,gh) \quad {\text{and}} \quad
(i,g)\bop(j,h)=(i,gh),
$$
is a disemigroup. It is known and easy to verify  (see, e.g., \cite[Propositions~2.3 and 2.4]{Liu04}) that $S$ is a generalized
digroup whose bar-units are  the elements $(i,1)$,
where $i\in I$.
Moreover, every generalized digroup is isomorphic to some $I\times G$, see \cite[Theorem~5]{SVWT16}.
Relative to a bar-unit $(u,1)$, the
left $\bop$-inverse and the right $\cop$-inverse of $(i,g)$
are 
$(u,g^{-1})$ and 
$(g^{-1}\cdot u,g^{-1})$,
respectively. These elements coincide for every $(i,g)$ if and only if $g\cdot u = u$ for all $g\in G$. Hence $S$ admits a structure of a digroup if and only if the action has a fixed point. Conversely, every digroup arises in this way from a group
action with a fixed point, see \cite[Theorem~4.8]{Kinyon07}. 
\end{example}

We now record an important special case of this example, which appears in \cite[Example~1.3(b)]{Loday01}.

\begin{example}\label{ex:projections8} Let the group $G$ 
in Example \ref{eq:gen_digroup} be the trivial group $\{1\}$. Identifying a pair $(i,1)$ with $i$, we obtain a generalized digroup $S$ with the operations given, for all $x,y\in S$, by
$$x\bop y=x \quad {\text{and}} \quad
x\cop y=y.
$$
Moreover, every element of $S$ is a bar-unit 
and 
$I_e(x)=J_e(x)=e$
for all $e,x\in S$. 
\end{example}

\section{Universal constructions}\label{s:universal}
In this section we present the constructions of the universal enveloping disemigroups of a semigroup and of the semigroup reflection of a disemigroup. The latter will play an important role in the sequel.

\subsection{The universal enveloping disemigroups of a semigroup}  Let ${\mathbf{DSgr}}$ denote the category of disemigroups and ${\mathbf{Sgr}}$ the category of semigroups. We consider two functors 
$$
\mathsf{F}_{\bop}, \mathsf{F}_{\cop}\colon {\mathbf{DSgr}} \to {\mathbf{Sgr}}
$$
given on objects by $(S; \bop,\cop)  \stackrel{\mathsf{F}_{\bop}}{\mapsto} (S; \cop)$ and $(S; \bop,\cop)  \stackrel{\mathsf{F}_{\cop}}{\mapsto} (S; \bop)$, respectively, which act identically on morphisms. Thus the functor $\mathsf{F}_{\bop}$ forgets the $\bop$-operation and the functor $\mathsf{F}_{\cop}$ forgets the $\cop$-operation.

We now construct the functor $\mathsf{U}_{\bop}:{\mathbf{Sgr}} \to {\mathbf{DSgr}}$ which freely adds the operation $\bop$ to a semigroup $(S;\cop)$ and prove
that it is a left adjoint to the functor $\mathsf{F}_{\bop}$. A dual construction then provides the functor 
$\mathsf{U}_{\cop}:{\mathbf{Sgr}} \to {\mathbf{DSgr}}$ which is the left adjoint to $\mathsf{F}_{\cop}$. 

Let $(S; \cop)$ be a semigroup. Inspired by the {\em square dimonoid} $S\times S$ of Loday~\cite[Example~1.3(c)]{Loday01}, we
define the disemigroup
$(U; \bop,\cop)=\mathsf{U}_{\bop}(S)$ as follows. We put 
$$
U=\{a\bop p\colon a,p\in S\} \sqcup S,
$$
where the $a\bop p$ are formal expressions, under the convention that $a\bop p=b\bop q$  
if and only if $a=b$ and $p=q$. It will be convenient to identify this set with $S\times S^1$ via the map given by $$a\bop b\mapsto (a,b), \quad a\mapsto (a,1),$$
where 
$S^1=S\sqcup\{1\}$ is the semigroup obtained from $S$ by adjoining an identity element $1\not\in S$ (regardless of whether $S$ already possesses an identity element). We define the operations on $U$ by:
$$
(a,p)\bop(b,q)=(a,\, p\cop b\cop q),
\quad
(a,p)\cop(b,q)=(a\cop p\cop b,\,q).
$$
The rationale behind these formulas is that in a disemigroup we have
$$
(a\bop p) \bop (b\bop q) = a \bop (p\cop b\cop q), \quad (a\bop p)\cop (b\bop q) = (a\cop p\cop b) \bop q.
$$
It is routine to verify that $(U; \bop,\cop)$ is a disemigroup. 

To define the functor $\mathsf{U}_{\bop}$ on morphisms, let $S=(S;\cop)$ and $S'=(S';\cop)$ be semigroups and $\varphi:S\to S'$ a morphism. Then setting
$$
\mathsf{U}_{\bop}(\varphi)(a,p)
=(\varphi(a),\varphi^1(p)),
$$
where $\varphi^1$ extends $\varphi$ by mapping $1$ to $1$, yields a $(\bop,\cop)$-morphism
$\mathsf{U}_{\bop}(\varphi):\mathsf{U}_{\bop}(S)\to \mathsf{U}_{\bop}(S')$. 
It is easy to see that this assignment defines a functor 
$$\mathsf{U}_{\bop}:{\mathbf{Sgr}} \to {\mathbf{DSgr}}.$$

\begin{proposition}\label{prop:adj} 
The functor $\mathsf{U}_{\bop}$ is a left adjoint to the functor $\mathsf{F}_{\bop}$. That is, for every semigroup
$S=(S;\cop)$ there is an injective $\cop$-morphism $\eta_S\colon S\to (U;\cop)$ given 
by $\eta_S(a)=(a,1)$ such that for any 
disemigroup $(T; \bop,\cop)$ and a $\cop$-morphism 
$$h\colon (S;\cop)\to (T;\cop)$$ there is a unique $(\bop,\cop)$-morphism
$$\overline h\colon (U; \bop,\cop)\to (T; \bop,\cop)$$ such that 
 $\mathsf{F}_{\bop}(\overline h)\,\eta_S=h$, that is, the following diagram commutes:
 $$
\begin{tikzcd}[column sep=large, row sep=large]
(S; \cop)
  \arrow[r, "\eta_S"]
  \arrow[dr, "h"']
&
(U;\cop)
  \arrow[d, dashed, "\mathsf{F}_{\bop}(\overline h)"]\\
& (T; \cop)
\end{tikzcd}
$$
The morphism $\overline{h}$ is given by
$\overline h(a,1)=h(a)$ and 
$\overline h(a,p)=h(a)\bop h(p)$, where $a,p\in S$.
\end{proposition}

\begin{proof}
The map
$\eta_S$ is clearly injective and it is a $\cop$-morphism since
$$
\eta_S(a\cop b)=(a\cop b,1)
=(a,1)\cop(b,1)=\eta_S(a)\cop\eta_S(b).
$$

Let now $(T;\bop,\cop)$ be a disemigroup and let
$h\colon (S; \cop)\to (T;\cop)$
be a $\cop$-morphism.
To show that $\overline h$ is a $(\bop,\cop)$-morphism, for $a,b,p,q\in S$, we calculate:
$$
\begin{aligned}
\overline h(a,p)\cop\overline h(b,q)
&=(h(a)\bop h(p))\cop(h(b)\bop h(q))
&\qquad&\text{by the definition of $\overline h$}\\
&=(h(a)\cop h(p))\cop(h(b)\bop h(q))
&&\text{by (D2)}\\
&=(h(a)\cop h(p)\cop h(b))\bop h(q)
&&\text{by (D3)}\\
&=h(a\cop p\cop b)\bop h(q)
&&\text{since $h$ preserves $\cop$}\\
&=\overline h(a\cop p\cop b,q)
&&\text{by the definition of $\overline h$}\\
&=\overline h((a,p)\cop(b,q))
&&\text{by the definition of $\cop$ in $U$}
\end{aligned}
$$
and

$$
\begin{aligned}
\overline h(a,p)\bop\overline h(b,q)
&=h(a)\bop h(p)\bop h(b)\bop h(q)
&\qquad&\text{by the definition of $\overline h$}\\
&=h(a)\bop(h(p)\cop h(b)\cop h(q))
&&\text{by (D1)}\\
&=h(a)\bop h(p\cop b\cop q)
&&\text{since $h$ preserves $\cop$}\\
&=\overline h(a,p\cop b\cop q)
&&\text{by the definition of $\overline h$}\\
&=\overline h((a,p)\bop(b,q))
&&\text{by the definition of $\bop$ in $U$}.
\end{aligned}
$$
The cases where one or both of the elements $p,q$ are equal to $1$ are treated similarly.

For $a\in S$ we have $\mathsf{F}_{\bop}(\overline h)\eta_S(a)=\overline h(a,1)=h(a)$, so that
$\mathsf{F}_{\bop}(\overline h) \eta_S=h$. Suppose that $k:(U; \bop,\cop)\to (T; \bop,\cop)$ is a $(\bop,\cop)$-morphism satisfying
$\mathsf{F}_{\bop}(k)\eta_S=h$. Then $k(a,1)=h(a)$ for all $a\in S$. For $b\in S$, in view of $(a,b)=(a,1)\bop(b,1)$, we have
$k(a,b)=k(a,1)\bop k(b,1)=h(a)\bop h(b)=\overline h(a,b)$. Therefore $k=\overline h$, which completes the proof.
\end{proof}

The semigroup $(S;\cop)$ can be identified with its isomorphic copy $\eta_S(S)$, so that the disemigroup $(U;\bop,\cop)={\mathsf U}_{\bop}(S)$ can be viewed as one obtained from the semigroup $(S;\cop)$ by freely adding  the $\bop$-operation to its signature. A dual construction takes a semigroup $(S;\bop)$ and freely adds the $\cop$-operation. It is natural to call the disemigroups ${\mathsf U}_{\bop}(S)$ and  ${\mathsf U}_{\cop}(S)$ the {\em universal enveloping disemigroups} of $S$.

\subsection{The semigroup reflection $\Q(S)$ of a disemigroup $S$}\label{subs:reflection}
Let ${\mathbf{DSgr_{ud}}}$ be the category of undirected disemigroups. There is an {\em inclusion functor} 
$$\mathsf{I}:{\mathbf{DSgr_{ud}}}\to{\mathbf{DSgr}}.$$
Furthermore, there is a functor
$${\mathsf J}\colon  {\mathbf{Sgr}}\to
{\mathbf{DSgr_{ud}}},$$
which takes a semigroup $(S;\cdot)$ to the undirected disemigroup $(S;\cdot,\cdot)$. It is immediate that this functor, together with the functor ${\mathsf F}_{\bop}\colon  {\mathbf{DSgr_{ud}}} \to {\mathbf{Sgr}}$, establishes an isomorphism between the categories ${\mathbf{Sgr}}$ and ${\mathbf{DSgr_{ud}}}$. We now describe the left adjoint to the functor ${\mathsf I}{\mathsf J} \colon {\mathbf{Sgr}} \to {\mathbf{DSgr}}$.

Following Smith \cite[Section 2.5]{Smith22}, by $\upsilon$ we denote the minimum congruence on a disemigroup $S$ that identifies all the pairs \mbox{$(a\bop b, a\cop b)$} where $a$ and $b$ run through $S$. Equivalently, $\upsilon$ is the minimum congruence such that the operations $\bop$ and $\cop$ coincide on the quotient disemigroup $S/\upsilon$, so $S/\upsilon$ is the maximum undirected quotient of $S$. In \cite[Section~2.5]{Smith22}, the disemigroup $S/\upsilon$ is termed the {\em semigroup replica} or {\em undirected replica} of $S$ and $\upsilon$ is termed the {\em undirected replica congruence}.
The natural map 
$$
\pi_S:S\to S/\upsilon
$$
will play an important role in our work. When the disemigroup $S$ is understood, we denote $\pi_S$ simply by $\pi$.
The semigroup 
$${\mathsf F}_{\cop}(S/\upsilon)=(S/\upsilon;\bop) = (S/\upsilon; \cop) = {\mathsf F}_{\bop}(S/\upsilon),$$
obtained from the undirected disemigroup $S/\upsilon$ by keeping only one of the two coinciding operations, will be denoted by $\Q(S)$. Note that ${\mathsf J}(\Q(S)) = S/\upsilon$. A disemigroup morphism $f:S\to S'$ induces a semigroup morphism
$\Q(f)\colon \Q(S) \to \Q(S')$ given by $\Q(f)(\pi_S(a))=\pi_{S'}(f(a))$. Since this assignment is clearly functorial, we have defined a functor 
$$\Q:{\mathbf{DSgr}}\to{\mathbf{Sgr}}.$$

\begin{example}
It is easy to show that $\Q(FD(X))$ is isomorphic to the free semigroup $X^+$ with the quotient map given by $(w,i)\mapsto w$.
\end{example}

\begin{example}\label{ex:gen_digroup2}
Consider the generalized digroup $S=I\times G$ from Example \ref{eq:gen_digroup}. 
We determine the congruence $\upsilon$ on $S$. Since $(i,1)\bop(j,g)=(i,g)$ and $(i,1)\cop(j,g)=(j,g)$, the definition of $\upsilon$
implies that $(i,g)\mathrel{\upsilon}(j,g)$ for all $i,j\in I$ and $g\in G$. In addition, the map $S\to G$ given by $(i,g)\mapsto g$
is a surjective morphism for both operations, so $\upsilon$ is its kernel. Hence $\Q(S)\simeq G$ and the map
$\pi\colon S\to \Q(S)$ is given by $(i,g)\mapsto g$. Note that $\pi^{-1}(1) = \{(i,1)\colon i\in I\}$ is the set of bar-units of $S$.
\end{example}

The following  universal property is given, without proof,  in \cite[Lemma 2.15]{Smith22}. For completeness, we prove it using our notation.

\begin{proposition}
Let $(S;\bop,\cop)$ be a disemigroup, $(T;\cdot)$ a semigroup and  $h:S\to\mathsf{I}{\mathsf J}(T)$ a morphism of disemigroups.
Then there is a unique morphism of semigroups
$\overline h: \Q(S) \to T$ such that
$\mathsf{I}\mathsf{J}(\overline h)\,\pi_S=h$, that is,
the following diagram commutes:
$$
\begin{tikzcd}[column sep=large, row sep=large]
S
  \arrow[r, "\pi_S"]
  \arrow[dr, "h"']
&
S/\upsilon
  \arrow[d, dashed, "\mathsf{I}\mathsf{J}(\overline h)"]
\\
& \mathsf{I}\mathsf{J}(T)
\end{tikzcd}
$$
The morphism $\overline h$ is given by
$\overline h(\pi_S(a))=h(a)$ for all $a\in S$.
Consequently, the functor $\Q$ is a left adjoint to the functor
$\mathsf{I}\mathsf{J}$. Further, the category ${\mathbf{DSgr_{ud}}}$ is a reflective
subcategory of the category ${\mathbf{DSgr}}$, the reflector being the functor ${\mathsf J}\Q$.
\end{proposition}

\begin{proof}
Since $\mathsf{I}\mathsf{J}(T)$ is undirected,  $h(a\cop b)=h(a\bop b)$ for all $a,b\in S$, so
$\ker h \supseteq \upsilon$. Consequently, the map $\overline h: \Q(S)\to T$,
given by $\overline h(\pi_S(a))=h(a)$, is well-defined. It is a semigroup morphism, since
$$
\overline h(\pi_S(a)\cop\pi_S(b))
=\overline h(\pi_S(a\cop b))
=h(a\cop b)
=h(a)\cdot h(b)
=\overline h(\pi_S(a))\cdot\overline h(\pi_S(b)).
$$
By definition, we have $\mathsf{I}\mathsf{J}(\overline h)\,\pi_S=h$.
If $k: \Q(S)\to T$ is a semigroup morphism satisfying
$\mathsf{I}\mathsf{J}(k)\pi_S=h$, then $\mathsf{I}\mathsf{J}(k)=\mathsf{I}\mathsf{J}(\overline h)$, since $\pi_S$ is surjective, hence $k={\overline h}$. It follows that ${\mathsf J}\Q$ is a left adjoint to the inclusion functor ${\mathsf I}$, so that ${\mathsf J}\Q$ is a reflector and thus the second statement follows. 
\end{proof}

We call the semigroup $\Q(S)$ the {\em semigroup reflection} of the disemigroup $S$. In the sequel, we will use the fact that, as a set, $\Q(S)$ equals $S/\upsilon$ and often identify $\Q(S)$ with $S/\upsilon$ provided that this does not cause ambiguity.

\subsection{The  biact structures on a disemigroup} \label{subs:actions}
Let $S$ be a disemigroup. Axiom (D3) ensures that the assignments
$$
S^\cop\times S\to S, \,\, (x,a)\mapsto x\cop a
\quad\text{and}\quad
S\times S^\bop\to S, \,\,(a,y)\mapsto a\bop y
$$
make $S$ an $(S;\cop)$--$(S;\bop)$ biact. We will frequently use the following extension of this biact. Fix an element $1\not \in S$ and set $1\cop a = a\bop 1=a$ for all $a\in S$. It is easy to see that this extends the $(S;\cop)$--$(S;\bop)$ biact structure on  $S$ to that of an $(S^1;\cop)$--$(S^1;\bop)$ biact. We also extend the map $\pi$ to the map
$\pi \colon S^1\to\Q(S)^1$ by setting $\pi(1)=1$.

\begin{lemma}\label{lem:action2}
Let $x,y,a\in S$ be such that $\pi(x)=\pi(y)$. Then
$$
x\cop a=y\cop a
\quad\text{and}\quad
a\bop x=a\bop y.
$$
\end{lemma}

\begin{proof}
Define a relation $\theta$ on $S$ by $x\mathrel{\theta}y$ if and only if $x\cop a=y\cop a$ and $a\bop x=a\bop y$
for all $a\in S$. By associativity of $\bop$ and $\cop$ and axioms (D1) and (D2), $\theta$ is a congruence on $S$ containing
every pair $(b\bop c,b\cop c)$, where $b,c\in S$. Hence $\upsilon\subseteq\theta$, which proves the assertion.
\end{proof}

It follows that $S$ is a  $\Q(S)^1$--$\Q(S)^1$ biact where
$$
\pi(x)\cdot a=x\cop a
\quad\text{and}\quad
a\cdot\pi(x)=a\bop x
$$
for all $x,a\in S$ and $1\cdot a =a = a\cdot 1$.  Moreover, $\pi$ is equivariant with respect to these actions, that is,
$$
\pi(s\cdot a\cdot t)=s\pi(a)t
$$
for all $a\in S$ and $s,t\in\Q(S)^1$.

It was shown by Zhuchok and Gorbatkov
\cite[Theorem 2.2]{ZG17} that every disemigroup arises from a semigroup $T$, a $T$--$T$ biact $X$ and
a biact morphism $\varphi\colon X\to T$, with the disemigroup operations on $X$ given by
$x\bop y=x\cdot\varphi(y)$ and $x\cop y=\varphi(x)\cdot y$.

\section{Relating the semigroup reducts of a disemigroup with its semigroup reflection}\label{s:relating}

Let $(S; \bop,\cop)$ be a disemigroup. In this section we study the relationship between the semigroups $(S; \bop)$, $(S; \cop)$ and $\Q(S)$.

\subsection{Idempotents}
We define three types of idempotent elements which one encounters in a disemigroup.

\begin{definition} ($\bop$-idempotents, $\cop$-idempotents and idempotents) Let $S$ be a disemigroup and $e\in S$. We say that $e$ is:
\begin{itemize}
\item a $\bop$-{\em idempotent} if  $e\bop e = e$,
\item a $\cop$-{\em idempotent} if  $e\cop e = e$,
\item an {\em idempotent} if it is a $\bop$-idempotent and a $\cop$-idempotent.  
\end{itemize}
We denote the sets of $\bop$-idempotents, $\cop$-idempotents and idempotents of $S$ by  $E_{\bop}(S)$, $E_{\cop}(S)$ and $E(S)$, respectively.
\end{definition}

If the disemigroup $S$ is undirected, then clearly $E_{\bop}(S)=E_{\cop}(S) = E(S)$. If $S$ is a semigroup, we, as usual, denote the set of its idempotents by $E(S)$.

It is immediate from Example~\ref{ex:gen_digroup2} that the idempotents of a generalized digroup coincide with
its bar-units. We now show that a disemigroup can contain $\bop$-idempotents which are not $\cop$-idempotents.

\begin{example}\label{eq:null}
Let $S$ be a set and fix an element $z\in S$. Define the operations $\bop$ and $\cop$ on $S$ by:
$$
\forall x,y\in S\colon \,\,x\bop y = x
\quad {\text{and}} \quad x\cop y=z.
$$
It is easy to check that $(S; \bop,\cop)$ is a disemigroup and that all elements of $S$ are $\bop$-idempotents while only $z$ is a $\cop$-idempotent. If  $|S|\geq 2$, any $x\in S\setminus \{z\}$ is thus a $\bop$-idempotent which is not a $\cop$-idempotent. 
\end{example}

The following proposition shows how idempotents arise  from $\bop$-idempotents, $\cop$-idempotents or idempotents of $\Q(S)$.

\begin{proposition}\label{prop:idemp1}
Let $S$ be a disemigroup.
\begin{enumerate}
\item Let $e\in S$ be such that $\pi(e)\in E(\Q(S))$. Then   $e\cop e \bop e \in E(S)$. Consequently, $\pi(E(S)) = E(\Q(S))$.
\item Let $e\in E_{\bop}(S)$. Then
$e\cop e\in E(S)\cap L_e^\bop$.
\item Let $e\in E_{\cop}(S)$. Then
$e\bop e\in E(S)\cap R_e^\cop$.
\end{enumerate}
\end{proposition}

\begin{proof}
(1) Let $f=e \cop e \bop e$. Since $\pi(f)=\pi(e)$,  applying Lemma \ref{lem:action2}, we have  $f\bop f=f\bop e= (e\cop e\bop e)\bop e = (e\cop e)\bop (e\bop e)$. In view of $\pi(e\bop e)=\pi(e)$, the latter rewrites to $e\cop e\bop e=f$, as desired. Dually, $f\cop f=f$.

(2) The assumption implies that $\pi(e)\in E(\Q(S))$. Applying part (1), we have
$$
e\cop e=e\cop(e\bop e)\in E(S).
$$
Observing that $e\bop(e\cop e)=e\bop(e\bop e)=e$, we have $e\cop e\in L_e^\bop$.

(3) This statement is dual to (2).
\end{proof}

\subsection{Green's relations and maximal subgroups}
We start by recalling several notions from semigroup theory. For undefined terminology, we refer the reader to any standard textbook on semigroups, for example, to Howie~\cite{Howie95} or Higgins~\cite{Higgins92}.

The {\em Green's relations} ${\mathcal L}$ and ${\mathcal R}$ on a semigroup $T$ are defined by
$$
a\mathrel{\mathcal L}b\Leftrightarrow T^1a=T^1b,
\quad
a\mathrel{\mathcal R}b\Leftrightarrow aT^1=bT^1.
$$
Furthermore, ${\mathcal H}={\mathcal L}\cap{\mathcal R}$, ${\mathcal D}={\mathcal L}\vee{\mathcal R}$ and
$a\mathrel{\mathcal J}b$ if and only if $T^1aT^1=T^1bT^1$. 

Let ${\mathcal K} \in \{{\mathcal L}, {{\mathcal R}}, {\mathcal D}, {\mathcal J}, {\mathcal H}\}$ be one of the symbols for the Green's relations. To distinguish among the Green's relations on the semigroups $(S;\bop)$, $(S;\cop)$ and $\Q(S)$, we will denote the
corresponding Green's relations by $\mathcal K^\bop$, $\mathcal K^\cop$ and $\mathcal K$, respectively.
 As usual, we denote a ${\mathcal K}$-class containing $a$ by $K_a$. Thus, for example, $R_a^{\bop}$ denotes the ${{\mathcal R}}^{\bop}$-class containing an element $a\in S$. Sometimes we will drop superscripts, when this does not lead to ambiguity. For example, we can refer to the relation ${{\mathcal R}}^{\cop}$ as the relation ${{\mathcal R}}$ on $(S; \cop)$. 

An element $a$ of a semigroup $T$ is called {\em regular} if there is $b\in T$ such that $a=aba$. Denoting $c=bab$, we have that $a=aca$ and $c=cac$, that is, the elements $a$ and $c$ are mutually {\em inverse}. The set of all regular elements of a semigroup $T$ is denoted by ${\mathrm{Reg}}(T)$. Idempotents are clearly regular elements. 

In the sequel, we will use some basic facts about Green's relations in semigroups. In particular, if a ${\mathcal D}$-class contains a regular element, then all its elements are regular, and such a ${\mathcal D}$-class is called {\em regular}. In a regular ${\mathcal D}$-class each ${\mathcal L}$-class and each ${{\mathcal R}}$-class contains at least one idempotent, see, e.g., \cite[Section 2.3]{Howie95}.

Let $S$ be a semigroup and $a\in S$. An element $u\in S$ is called a {\em weak left local unit} (resp. a
{\em weak right local unit}) for $a$ if $ua=a$ (resp. $au=a$). Clearly, regular elements admit weak left local units and weak right local units.

\begin{proposition}\label{prop:weak_lu}
Let $S$ be a disemigroup and let $a\in S$ admit a weak left local unit in $(S;\bop)$. Then:
\begin{enumerate}
\item If $x,y\in S^1$, then $a\bop x=a\bop y$ if and only if $\pi(a)\pi(x)=\pi(a)\pi(y)$.
\item If $b\in S$ also admits a weak left local unit in $(S;\bop)$,
then $a\mathrel{\mathcal L^\bop}b$ if and only if $\pi(a)\mathrel{\mathcal L}\pi(b)$.
\end{enumerate}
Dual statements hold under the assumption that $a$ admits a weak right local unit in $(S;\cop)$.
\end{proposition}

\begin{proof}
For the duration of this proof, we fix $u\in S$ such that $a=u\bop a$. The forward implications in both parts are immediate
since $\pi$ is a morphism.

(1) Suppose that $\pi(a)\pi(x)=\pi(a)\pi(y)$. Then $\pi(a\bop x)=\pi(a\bop y)$, so in view of Lemma~\ref{lem:action2},
we obtain $a\bop x=u\bop(a\bop x)=u\bop(a\bop y)=a\bop y$. 

(2) Let $\pi(a)\mathrel{\mathcal L}\pi(b)$. Then $\pi(a)=\pi(x)\pi(b)=\pi(x\bop b)$ for some $x\in S^1$, so by Lemma~\ref{lem:action2},
$$
a=u\bop a=u\bop(x\bop b)=(u\bop x)\bop b,
$$
whence we have an inclusion $S^1\bop a\subseteq S^1\bop b$ of principal left ideals of $(S;\bop)$. By symmetry, we also
have the reverse inclusion, hence $a\mathrel{\mathcal L^\bop}b$. 
\end{proof}

\begin{corollary}\label{cor:green_bijections}
Let $S$ be a disemigroup and let $a\in S$ admit a weak left local unit in $(S;\bop)$. Then $\pi$ restricts to bijections
$$
R_a^\bop\to R_{\pi(a)}
\quad\text{and}\quad
H_a^\bop\to H_{\pi(a)}.
$$
Dual statements hold under the assumption that $a$ admits a weak right local unit in $(S;\cop)$.
\end{corollary}

\begin{proof}
Clearly, $\pi(R_a^\bop)\subseteq R_{\pi(a)}$. Since $R_a^\bop\subseteq a\bop S^1$, Proposition~\ref{prop:weak_lu}(1)
implies that $\pi$ is injective on $R_a^\bop$. Let $c\in R_{\pi(a)}$. Then $c=\pi(a)\pi(x)$ and
$\pi(a)=c\pi(y)$ for some $x,y\in S^1$, whence $\pi(a)\pi(x)\pi(y)=\pi(a)$. Applying Proposition~\ref{prop:weak_lu}(1), we have
$(a\bop x)\bop y=a$, so $a\bop x\in R_a^\bop$. Since $\pi(a\bop x)=c$, this proves the first statement.

Let $u\in S$ be such that $a=u\bop a$. Since $u\bop(a\bop x)=(u\bop a)\bop x=a\bop x$ for all $x\in S^1$,
$u$ is a weak left local unit for every element of $R_a^\bop$ in $(S;\bop)$. The second assertion now follows from the first
one and Proposition~\ref{prop:weak_lu}(2).
\end{proof}

We obtain the following  connection between the group ${\mathcal H}$-classes of $(S;\bop)$, $(S;\cop)$ and $\Q(S)$.

\begin{proposition}\label{prop:group_iso}
Let $S$ be a disemigroup. Then:
\begin{enumerate}
\item If $e\in E_\bop(S)$, then the map
$\pi|_{H_e^\bop}\colon (H_e^\bop;\bop)\to H_{\pi(e)}$
is a group isomorphism with the inverse isomorphism given by $g\mapsto e\bop x$, where $x\in\pi^{-1}(g)$. The dual statement holds for $e\in E_{\cop}(S)$.

\item If $e\in E(S)$, then the map
$\varphi\colon (H_e^\bop;\bop)\to(H_e^\cop;\cop)$ given by $\varphi(x)=x\cop e$
is a group isomorphism with the inverse isomorphism given by $\varphi^{-1}(y)=e\bop y$.
\end{enumerate}
\end{proposition}

\begin{proof}
(1) Since $\pi$ is a morphism, the bijection $\pi|_{H_e^\bop}\colon H_e^\bop\to H_{\pi(e)}$
of Corollary~\ref{cor:green_bijections} is a group isomorphism. If $x\in H_e^\bop$ and $y\in\pi^{-1}(\pi(x))$,
then $e\bop y=e\bop x=x$ by Lemma~\ref{lem:action2}, proving the claim about the inverse isomorphism.

(2) By part (1) and its dual, the map $\varphi=(\pi|_{H_e^\cop})^{-1}\pi|_{H_e^\bop}$
is a group isomorphism and is given by $\varphi(x)=x\cop e$. Similarly, $\varphi^{-1}(y)=e\bop y$.
\end{proof}

\section{Green's relations on a disemigroup}\label{s:Green}
In this section we define and study Green's relations on a disemigroup $(S;\bop,\cop)$. Unlike Green's relations on $(S;\bop)$ and $(S;\cop)$, these involve both of the operations $\bop$ and $\cop$.

\subsection{Green's relations on a disemigroup and their first properties}
Let $(S;\bop,\cop)$ be a disemigroup.
Viewing $S$ as an
$(S;\cop)$--$(S;\bop)$ biact or as a $\Q(S)$--$\Q(S)$-biact, as in
Section~\ref{subs:actions}, one can associate to $S$ the Green's relations  for semigroup biacts defined in \cite{KKM_book} and further studied by Mary in \cite{Mary19}.\footnote{There is a typo in the definitions of
$\mathcal L$, $\mathcal R$ and $\mathcal J$ in
\cite[Section~3.1]{Mary19}: $t,t'\in T$ and $s,s'\in S$
should be $t,t'\in T^1$ and $s,s'\in S^1$, respectively.} 
This leads to the  following definition of Green's relations on a disemigroup.

\begin{definition} (Green's relations on a disemigroup)
Let $(S; \bop,\cop)$ be a disemigroup. We define the Green's relations ${\mathcal L}, {{\mathcal R}}, {\mathcal D}, {\mathcal J}$ and ${\mathcal H}$ on $(S; \bop,\cop)$ as follows.
\begin{itemize}
\item We put ${\mathcal L} = {\mathcal L}^{\cop}$. That is, 
$a \mathrel{\mathcal{L}} b$ if and only if $S^1 \cop a = S^1 \cop b$.
\item We put ${{\mathcal R}} = {{\mathcal R}}^{\bop}$. That is, 
$a \mathrel{\mathcal{R}} b$ if and only if $a \bop S^1  = b \bop S^1$.
\item We put ${\mathcal D} = {\mathcal L} \vee {{\mathcal R}}$ to be the join of ${\mathcal L}$ and ${\mathcal R}$ in the lattice of equivalence relations on $S$. 
\item We put ${\mathcal H} = {\mathcal L} \cap {{\mathcal R}}$.
\item Finally, we put $a \mathrel{\mathcal J} b$ if and only if $S^1 \cop a \bop S^1 = S^1\cop b \bop S^1$.
\end{itemize}
Here, as before, $S^1\cop a$ stands for $(S\cop a) \cup \{a\}$, with other expressions involving $S^1$ having a similar meaning.
\end{definition}

It is immediate from the definition that ${\mathcal D}\subseteq {\mathcal J}$. Furthermore, it is easy to see that $\mathcal R$ is a left congruence and $\mathcal L$ is a right congruence for both of the semigroups
$(S;\bop)$ and $(S;\cop)$. In view of \cite[Proposition~4.48]{KKM_book} (see also \cite[Lemma~3.3]{Mary19}), we have 
$$
{\mathcal L}^{\cop} \circ {\mathcal R}^{\bop} = {\mathcal R}^{\bop}\circ {\mathcal L}^{\cop},
$$
where $\circ$ denotes the product of relations. Thus the relations ${\mathcal L}$ and ${\mathcal R}$ on a disemigroup commute. This implies that ${\mathcal D} = {\mathcal L}\circ {\mathcal R} = {\mathcal R}\circ {\mathcal L}$. 

In contrast, the relations $\mathcal L^{\bop}$ and $\mathcal R^{\cop}$ on a disemigroup do not commute
in general, as the following example shows.

\begin{example}\label{ex:n19a}
Consider the disemigroups $A=\{0,a\}$ and $B=\{0,b\}$ with the operations given by
$x\bop y=0$, $x\cop y=y$ and $u\bop v=u$, $u\cop v=0$
for all $x,y\in A$ and $u,v\in B$, see Example~\ref{eq:null} and its dual.
Then the operations in the disemigroup $S=A\times B$ are given by $(x,u)\bop(y,v)=(0,u)$ and $(x,u)\cop(y,v)=(y,0)$.
It is easy to check that the only nonsingleton $\mathcal L^{\bop}$-class of $S$ is $\{0\}\times B$,
and the only nonsingleton $\mathcal R^{\cop}$-class of $S$ is $A\times\{0\}$. Thus $(0,b)\mathrel{\mathcal L^{\bop}}(0,0)
\mathrel{\mathcal R^{\cop}}(a,0)$. However, $R^{\cop}_{(0,b)}=\{(0,b)\}$ and $L^{\bop}_{(a,0)}=\{(a,0)\}$.
Hence $\mathcal L^{\bop}\circ\mathcal R^{\cop}\neq\mathcal R^{\cop}\circ\mathcal L^{\bop}$.
\end{example}

As will be shown in Corollary~\ref{cor:reg_green2}, in the important special case where $S$ is a regular disemigroup, the relations $\mathcal L^{\bop}$ and $\mathcal R^{\cop}$ do commute.

If the operations $\bop$ and $\cop$ on $S$ coincide, the introduced relations become the usual Green's relations on the semigroup $(S;\bop) = (S;\cop) = \Q(S)$. 

For $\mathcal K\in\{\mathcal L,\mathcal R,\mathcal D, \mathcal H,\mathcal J\}$, we denote the $\mathcal K$-class
of an element $a\in S$ by $K_a$. By definition, we have $L^{\cop}_a = L_a$ and $R^{\bop}_a = R_a$ for all $a\in S$.

Green's relations on both the disemigroup $S$ and the semigroup $\Q(S)$ will be denoted by  ${\mathcal L}, {{\mathcal R}}, {\mathcal D}, {\mathcal H}, {\mathcal J}$. However, this will not lead to confusion as it will always be clear from the context with which of these objects we work.  

For $s\in S^1$, define the {\em right} and {\em left translations} $\rho_s,\lambda_s\colon S\to S$ by
$$
\rho_s(x)=x\bop s, \quad \lambda_s(x)=s\cop x.
$$
In particular, $\rho_1=\lambda_1$ is the identity map on $S$.

The following extends Green's lemma~\cite[Lemmas~2.2.1 and~2.2.2]{Howie95} to disemigroups and is a consequence of \cite[Lemmas~3.5 and~3.6]{Mary19}, applied to the $(S;\cop)$--$(S;\bop)$ biact $S$.

\begin{theorem}
\label{thm:green}
Let $S$ be a disemigroup and $a,b\in S$.
\begin{enumerate}
\item
Suppose that $a\mathrel{{\mathcal R}}b$ and let $s,t\in S^1$ be such that $b=a\bop s$ and $a=b\bop t$. Then
$$
\rho_s|_{L_a}\colon L_a\to L_b \quad {\text{and}} \quad \rho_t|_{L_b}\colon L_b\to L_a
$$
are mutually inverse bijections. Moreover,
$x\mathrel{{\mathcal R}}\rho_s(x)$ for all $x\in L_a$.

\item
Suppose that $a\mathrel{\mathcal L}b$ and let $s,t\in S^1$ be such that
$b=s\cop a$ and $a=t\cop b$. Then
$$
\lambda_s|_{R_a}\colon R_a\to R_b \quad {\text{and}} \quad
\lambda_t|_{R_b}\colon R_b\to R_a
$$
are mutually inverse bijections. Moreover, $x\mathrel{\mathcal L}\lambda_s(x)$ for all $x\in R_a$.
\end{enumerate}
\end{theorem}

The following corollary is a consequence of \cite[Lemma~3.3 and Corollary~3.7]{Mary19} and extends the classical results about the `egg-box' structure of ${\mathcal D}$-classes of semigroups
\cite[Section~2.2]{Howie95}.

\begin{corollary}\label{cor:eggbox}
Let $D$ be a ${\mathcal D}$-class of a disemigroup $S$. Then every ${\mathcal R}$-class and every ${\mathcal L}$-class which are contained in $D$ have a nonempty intersection. These intersections are the ${\mathcal H}$-classes in $D$, which are all of the
same cardinality.
\end{corollary}

The following statement, saying that idempotents are left identities for their $\mathcal R$-classes and right identities for their
$\mathcal L$-classes with respect to both operations, generalizes \cite[Proposition~2.3.3]{Howie95}.

\begin{proposition}
\label{prop:idempotent_RL}
Let $S$ be a disemigroup and $e\in E(S)$. Then:
\begin{enumerate}
\item $e\bop a=e\cop a=a$ for all $a\in R_e$;
\item $a\bop e=a\cop e=a$ for all $a\in L_e$.
\end{enumerate}
\end{proposition}

\begin{proof}
(1) Let $a\in R_e$ and let $s\in S^1$ be such that
$a=e\bop s$. Then
$$
e\bop a=e\bop(e\bop s)=(e\bop e)\bop s=e\bop s=a.
$$
Furthermore, applying (D3), we have
$$
e\cop a=e\cop(e\bop s)=(e\cop e)\bop s=e\bop s=a.
$$
(2) This follows dually.
\end{proof}

The next result extends the classical Miller--Clifford theorem \cite[Theorem~1.2.5]{Higgins92}.

\begin{theorem}
\label{thm:miller_clifford}
Let $S$ be a disemigroup and $a,b\in S$.
The following conditions are equivalent:
\begin{enumerate}
\item
$L_a\cap R_b$ contains an idempotent;
\item
$a\bop b=a\cop b \in R_a\cap L_b$.
\end{enumerate}
\end{theorem}

\begin{proof}
$(1) \Rightarrow (2)$
Suppose (1) holds and let $e\in L_a\cap R_b$ be an idempotent. Let $u,v,s,t\in S^1$ satisfy
$$a=u\cop e,\quad e=v\cop a,\quad b=e\bop s,\quad e=b\bop t.
$$
Bearing in mind that $e\bop e=e$ and $e\cop e=e$, and applying (D3), we have:
$$
a\bop b= (u\cop e)\bop (e\bop s)
= u\cop (e\bop e)\bop s = u\cop e\bop s.
$$
Similarly, one shows that $a\cop b= u\cop e\bop s$, so that $a\bop b = a\cop b$. Moreover, since
$a\bop b=a\bop s$ and, by (D3), $(a\bop b)\bop t=u\cop(b\bop t)=u\cop e=a$, we have $(a\bop b) \mathrel{{\mathcal R}} a$.
A dual argument shows that $(a\cop b) \mathrel{\mathcal L} b$. Therefore, $a\bop b \in R_a\cap L_b$.

$(2) \Rightarrow (1)$
Suppose (2) holds and let $c=a\bop b = a\cop b$. Let $u,v\in S^1$ satisfy
$$
a=c\bop u
\quad {\text{and}} \quad b=v\cop c.
$$
Then, by (D3), $v\cop a=v\cop(c\bop u)=(v\cop c)\bop u=b\bop u$. Denoting $e = v\cop a = b\bop u$, and applying (D3) again, we write $a$ as $a=c\bop u=(a\cop b)\bop u = a\cop(b\bop u)=a\cop e$. It follows that $e\mathrel{\mathcal L}a$. Similarly, $e\mathrel{{\mathcal R}} b$, so $e\in L_a\cap R_b$. Finally, the calculations
$$
\begin{aligned}
e\bop e
&=e\bop(b\bop u)=(e\bop b)\bop u
=b\bop u=e,\\
e\cop e
&=(v\cop a)\cop e
=v\cop(a\cop e)
=v\cop a=e
\end{aligned}
$$
show that $e$ is an idempotent.
\end{proof}
    
\subsection{Regular elements and regular ${\mathcal D}$-classes}\label{subs:reg_elem}
In this subsection, we define regular elements in a disemigroup and extend some well-known results for regular ${\mathcal D}$-classes of semigroups to disemigroups.

We will denote the sets 
of regular elements of $(S;\bop)$ and $(S;\cop)$ by  $\Reg_{\bop}(S)$ and $\Reg_{\cop}(S)$, respectively.

\begin{definition} (Regular elements)\label{def:reg}
An element $a$ of a disemigroup $S$ will be called \emph{regular} 
if there is $b\in S$ such that
$a\bop b\bop a=a$
and
$a\cop b\cop a=a$.
The set of regular elements of $S$ will be denoted by ${\mathrm{Reg}}(S)$.
\end{definition}

Clearly, $\mathrm{Reg}(S)\subseteq
\mathrm{Reg}_{\bop}(S)\cap\mathrm{Reg}_{\cop}(S)$.

\begin{lemma}\label{lem:regular_coincide}
Let $S$ be a disemigroup. Then $\mathrm{Reg}(S)=\mathrm{Reg}_{\bop}(S)\cap\mathrm{Reg}_{\cop}(S)$.
\end{lemma}

\begin{proof}
Let $a\in\mathrm{Reg}_{\bop}(S)\cap\mathrm{Reg}_{\cop}(S)$. If $b,c\in S$ are such that $a\bop b\bop a=a$ and $a\cop c\cop a=a$, we have:
$$
a\cop b\cop a
=a\cop b\cop(a\cop c\cop a)
=(a\bop b\bop a)\cop c\cop a
=a\cop c\cop a=a.
$$
Thus $a\in \mathrm{Reg}(S)$.
\end{proof}

We now provide an extension of the well-known characterization of regular $\mathcal D$-classes in semigroups
\cite[Proposition~2.3.1]{Howie95}.

\begin{theorem}\label{thm:char_reg_D}
Let $D$ be a $\mathcal D$-class of a disemigroup $S$. The following statements are equivalent:
\begin{enumerate}
\item $D$ contains a regular element;
\item $D$ contains an idempotent;
\item every element of $D$ is regular.
\end{enumerate}
\end{theorem}

\begin{proof}
$(1)\Rightarrow(2)$ Let $a\in D$ be regular and let $b\in S$ satisfy $a\bop b\bop a=a$ and $a\cop b\cop a=a$.
Put $e=a\bop b$. Clearly, $e\in R_a$ and $e\bop e=e$. Applying (D2) and (D3), we now have
$$
e\cop e=(a\cop b\cop a)\bop b=a\bop b=e.
$$
Thus $e$ is an idempotent in $R_a\subseteq D$.

$(2)\Rightarrow(3)$ Let $e\in D$ be an idempotent and let $a\in D$. Let $c\in L_a\cap R_e$ and $t\in S$ be such that
$e=c\bop t$. Since $c\in R_e$, we have $e\cop c=c$. Applying (D2), we obtain
$$
c\cop t\cop c=(c\bop t)\cop c=e\cop c=c.
$$
Thus $c\in\mathrm{Reg}_{\cop}(S)$, so $a\in L_c\subseteq\mathrm{Reg}_{\cop}(S)$. That $a\in\mathrm{Reg}_{\bop}(S)$ follows dually. Hence $a$ is regular by Lemma~\ref{lem:regular_coincide}.

$(3)\Rightarrow(1)$ This is immediate.
\end{proof}

We will call a $\mathcal D$-class $D$ of $S$ containing a regular element a \emph{regular $\mathcal D$-class}.

The following statement extends \cite[Proposition~2.3.2]{Howie95}.

\begin{proposition}
Let $D$ be a regular $\mathcal D$-class of a disemigroup $S$. Then every $\mathcal R$-class and every $\mathcal L$-class
contained in $D$ contains an idempotent.
\end{proposition}

\begin{proof}
Let $a\in D$. It follows from the proof of the implication (1)$\Rightarrow$(2) of Theorem~\ref{thm:char_reg_D}
that $R_a$ contains an idempotent. Dually, $L_a$ contains an idempotent.
\end{proof}

\begin{proposition}\label{prop:reg2}
Let $S$ be a disemigroup and $e\in\Reg(S)$. Then:
$$
e\in E_{\bop} \,(S)\Longleftrightarrow \,
e\in E_{\cop} \,(S)\Longleftrightarrow \,
e\in E(S) \,\Longleftrightarrow \,
\pi(e)\in E(\Q(S)).
$$
\end{proposition}

\begin{proof}
Since $e\in\Reg(S)$, it admits a weak left local unit in $(S;\bop)$ and a weak right local unit in $(S;\cop)$. Applying Proposition~\ref{prop:weak_lu}(1) and its dual for $x=e$ and $y=1$, we obtain that each of the equalities
$e\bop e=e$ and $e\cop e=e$ is equivalent to $\pi(e)^2=\pi(e)$.\end{proof}

For a Green's relation ${\mathcal K}\in \{{\mathcal L}, {{\mathcal R}}, {\mathcal D}, {\mathcal J}, {\mathcal H}\}$, by a {\em regular ${\mathcal K}^{\bop}$-class} or a {\em regular ${\mathcal K}^{\cop}$-class} we mean a regular ${\mathcal K}$-class in the semigroup $(S;\bop)$ or in the semigroup $(S;\cop)$.

\begin{proposition}\label{prop:reg22}
Let $S$ be a disemigroup and $a\in\Reg(S)$. Then:
\begin{enumerate}
\item $L_a=L_a^{\cop}\subseteq L_a^{\bop}$ and $R_a=R_a^{\bop}\subseteq R_a^{\cop}$;
\item $D_a\subseteq D_a^{\bop}\cap D_a^{\cop}$;
\item
$H_a=H_a^{\bop}\cap H_a^{\cop}$.
\end{enumerate}
\end{proposition}

\begin{proof}
(1) Let $b\in L_a$. Since $a$ is regular, so is $b$. As $\pi(a)\mathrel{\mathcal L}\pi(b)$, Proposition~\ref{prop:weak_lu}(2) yields
$b\mathrel{\mathcal L^{\bop}}a$. The second inclusion follows dually.

(2) Let $b\in D_a$ and $c\in L_a\cap R_b$. Part (1) implies that $a\mathrel{\mathcal L^{\bop}}c\mathrel{\mathcal R^{\bop}}b$
and $a\mathrel{\mathcal L^{\cop}}c\mathrel{\mathcal R^{\cop}}b$. It follows that $D_a\subseteq D_a^{\bop}\cap D_a^{\cop}$.

(3) In view of part (1), we have
$$
H_a^{\bop}\cap H_a^{\cop}
=L_a^{\bop}\cap R_a^{\bop}\cap L_a^{\cop}\cap R_a^{\cop}
=L_a^{\cop}\cap R_a^{\bop}=H_a,
$$
as desired.
\end{proof}

It follows from Lemma~\ref{lem:regular_coincide} and Proposition~\ref{prop:reg22}(2) that the intersection of
a regular $\mathcal D^{\bop}$-class and a regular $\mathcal D^{\cop}$-class is either empty or a disjoint
union of regular $\mathcal D$-classes.

The following example shows that the inclusions in Proposition \ref{prop:reg22} can be proper.

\begin{example}\label{ex:projections_cont} 
Let $S$ be the generalized digroup from
Example~\ref{ex:projections8}. It is easy to see that
${\mathcal D}^\cop = {\mathcal D}^{\bop}$ is the universal relation and
 ${\mathcal L}^{\cop}={\mathcal R}^{\bop}$ is the trivial relation on $S$.
Since ${\mathcal D}={\mathcal L}^\cop\circ{\mathcal R}^\bop$,
${\mathcal D}$ is the trivial relation on $S$. Hence the intersection of the unique regular $\mathcal D^\bop$-class and the unique regular $\mathcal D^\cop$-class is the union of singleton regular $\mathcal D$-classes $\{s\}$, where $s\in S$.
\end{example}

\subsection{Inverses and strong inverses}\label{subs:inverses}
We now introduce and study two notions of an inverse of an element of a disemigroup, both generalizing the classical
notion of an inverse in a semigroup. 

\begin{definition}\label{def:inv} (Inverses and strong inverses)
Let $(S; \bop,\cop)$ be a disemigroup and  $a,b\in S$.
\begin{itemize}
\item We say that $b$ is a $\bop$-{\em inverse} of $a$ if $a\bop b\bop a=a$ and $b\bop a\bop b=b$. The set of $\bop$-inverses of $a$ will be denoted by $V_{\bop}(a)$. We define a $\cop$-{\em inverse} of $a$ similarly and denote the set of $\cop$-inverses of $a$ by $V_{\cop}(a)$.

\item We say that $b$ is an {\em inverse} of $a$ if it is both a $\bop$-inverse and a $\cop$-inverse of $a$.
We denote the set of all inverses of $a$ by $V(a) = V_{\bop}(a) \cap V_{\cop}(a)$.

\item We say that $b$ is a {\em strong inverse} of $a$ if $b\in V(a)$ and, in addition,
$$a\bop b=a\cop b \quad {\text{and}} \quad b\bop a=b\cop a.
$$
We denote the set of all strong inverses of $a$ by $V^s(a)$. 
\end{itemize}
\end{definition}
The definition implies that $V^s(a)\subseteq  V(a) \subseteq {\mathrm{Reg}}(S)$. The significance of strong inverses will
become clear from Remark \ref{rem:need_strong} as well as their role for the notion of an inverse disemigroup. 

The following lemma shows that in the definition of $V^s(a)$ it suffices to require only one of the equalities $a\bop b=a\cop b$ or $b\bop a=b\cop a$.

\begin{lemma} \label{lem:inv30}
Let $a\in S$ and $b\in V(a)$. Then each of the equalities $a\bop b=a\cop b$ and $b\bop a=b\cop a$ implies the other.
\end{lemma}

\begin{proof}
Suppose that $a\bop b=a\cop b$. Applying the assumption and (D3), we have:
$$b\bop a
=((b\cop a)\cop b)\bop a
=b\cop((a\cop b)\bop a)
=b\cop((a\bop b)\bop a)
=b\cop a.
$$
The other implication follows by swapping $a$ and $b$.
\end{proof}

\begin{proposition}\label{prop:regular6o}
Let $S$ be a disemigroup and $a\in S$. Then
$$
a\in\mathrm{Reg}(S)
\,\,\Longleftrightarrow \,\, V(a)\ne\varnothing
\,\, \Longleftrightarrow \,\, V^s(a)\ne\varnothing.
$$
\end{proposition}

\begin{proof}
If $V(a)\ne\varnothing$ or $V^s(a)\ne\varnothing$, then clearly $a\in\Reg(S)$. Since $V^s(a)\subseteq V(a)$, it thus suffices
to show that $a\in\Reg(S)$ implies $V^s(a)\ne\varnothing$.

Let $u\in S$ satisfy $a\bop u\bop a=a$ and $a\cop u\cop a=a$. Put $b=u\cop a\bop u$. Applying (D1)--(D3), we have
$$
a\bop b=a\bop u\bop a\bop u=a\bop u
=(a\cop u\cop a)\bop u=a\cop b.
$$
Furthermore, $a\bop b\bop a=a\bop u\bop a=a$ and
$$
b\bop a\bop b=(u\cop a)\bop b
=u\cop(a\bop b)=u\cop(a\bop u)=b.
$$
Hence $b\in V_{\bop}(a)$ and, dually, $b\in V_{\cop}(a)$. Thus $b\in V^s(a)$ by Lemma~\ref{lem:inv30}.
\end{proof}

The following theorem refines and extends the classical result on the location of inverses in regular $\mathcal D$-classes of
semigroups \cite[Theorem~2.3.4]{Howie95}.

\begin{theorem}\label{thm:location_inv}
Let $a$ be an element of a regular $\mathcal D$-class $D$
of a disemigroup $S$. Then:
\begin{enumerate}
\item If $a'\in V(a)$, then $a\bop a'$, $a\cop a'$, $a'\bop a$ and $a'\cop a$ are idempotents. Moreover,
\begin{equation}\label{eq:thm:location_inv} a\bop a'\in R_a,\quad a\cop a'\in L_{a'},\quad a'\bop a\in R_{a'},\quad a'\cop a\in L_a.
\end{equation}

\item Let $a'\in V(a)$. Then $a'\in V^s(a)$ if and only if one (equivalently, all) of the following conditions holds:
$$
a\bop a'\in L_{a'},\quad a\cop a'\in R_a,\quad
a'\bop a\in L_a,\quad a'\cop a\in R_{a'}.
$$
In this case, $a'\in D$.

\item If $b\in D$ is such that $R_a\cap L_b$ and $L_a\cap R_b$ contain idempotents $e$ and $f$, respectively, then $H_b$
contains an inverse $a'$ of $a$, which is a strong inverse satisfying
$$
a\bop a'=a\cop a'=e
\quad\text{and}\quad
a'\bop a=a'\cop a=f.
$$

\item No $\mathcal H$-class contains more than one inverse of $a$.
\end{enumerate}
\end{theorem}

\begin{proof}
(1) The containments \eqref{eq:thm:location_inv} hold by \cite[Theorem~2.3.4]{Howie95}. Since $a$ and $a'$ are regular
and $\pi(a')\in V(\pi(a))$, the elements $a\bop a'$, $a\cop a'$, $a'\bop a$ and $a'\cop a$ are regular by
Theorem~\ref{thm:char_reg_D} and their images under $\pi$ are idempotents in $\Q(S)$. Invoking Proposition~\ref{prop:reg2}, we conclude that these elements are idempotents.

(2) Suppose that $a'\in V^s(a)$. Then all four conditions follow from (1) and the definition of a strong inverse.
In particular, $a\mathrel{\mathcal R}a\bop a'\mathrel{\mathcal L}a'$, whence $a'\in D$.

Suppose now that $a\bop a'\in L_{a'}$. By part (1), $a\bop a'$ is an idempotent in $R_a\cap L_{a'}$.
Applying Theorem~\ref{thm:miller_clifford}, we obtain $a'\bop a=a'\cop a$. Thus $a'\in V^s(a)$ by
Lemma~\ref{lem:inv30}. The remaining implications follow similarly.

(3) Let $u,v\in S^1$ satisfy $a\bop u=e$ and $v\cop a=f$.
Applying (D3), we have
$$
v\cop e=v\cop(a\bop u)=(v\cop a)\bop u=f\bop u.
$$
Put $a'=v\cop e=f\bop u$. Since $a\in R_e\cap L_f$, Proposition~\ref{prop:idempotent_RL} yields
$e\bop a=e\cop a=a$ and $a\bop f=a\cop f=a$. It follows that
$$
a\bop a'=a\bop(f\bop u)=a\bop u
=a\cop(f\bop u)=a\cop a'=e
$$
and, dually, $a'\bop a=a'\cop a=f$. Thus $a'\mathrel{\mathcal L}e$ and $a'\mathrel{\mathcal R}f$,
whence $a'\in H_b$. Applying Proposition~\ref{prop:idempotent_RL} again, we obtain
$a'\in V^s(a)$.

(4) Let $b,c\in V(a)$ be such that $b\mathrel{\mathcal H}c$. Since $b$ and $c$ are regular, Proposition~\ref{prop:reg22}(3)
implies that $b\mathrel{\mathcal H^{\bop}}c$. As $b,c\in V_{\bop}(a)$, it follows from
\cite[Theorem~2.3.4(3)]{Howie95} that $b=c$.
\end{proof}

Unlike in the setting of semigroups, an inverse of a regular element $a$ of a disemigroup does not need to belong to the $\mathcal D$-class $D_a$, as the following example shows.

\begin{example}
Let $S$ be a disemigroup from Example~\ref{ex:projections8} and $a,b\in S$ be distinct elements.
Then $b\in V(a)$, whereas $D_a=\{a\}$, so $b\not\in D_a$. Moreover, it is easy to see that 
$V(a)=S$ and $V^s(a)=\{a\}$, which shows that the inclusion $V^s(a)\subseteq V(a)$ can be proper.
\end{example}

\begin{remark}\label{rem:need_strong} It follows that,
to extend the crucial property of semigroups on locating the inverses of regular elements within their ${\mathcal D}$-classes, the direct generalization of the notion of an inverse  does not suffice, which justifies the need for the more restrictive but
well-behaved notion of a strong inverse.
\end{remark}

We proceed to a characterization of the set $V(a)$ for a regular element $a\in S$.

\begin{proposition}\label{prop:reg_inverses}
Let $S$ be a disemigroup and $a\in\Reg(S)$. Then
$$
V_{\bop}(a)\cap\Reg(S)
=V_{\cop}(a)\cap\Reg(S)
=\pi^{-1}(V(\pi(a)))\cap\Reg(S)=V(a).
$$
\end{proposition}

\begin{proof}
Let $b\in\Reg(S)$. Applying Proposition~\ref{prop:weak_lu}(1) with $x=b\bop a$ and $y=1$, and its dual with $x=a\cop b$
and $y=1$, we have:
$$
a\bop b\bop a=a \, \Longleftrightarrow \, \pi(a)\pi(b)\pi(a)=\pi(a)
\, \Longleftrightarrow \, a\cop b\cop a=a.
$$
Combining these equivalences with those obtained by swapping $a$ and $b$, we obtain the required equalities.
\end{proof}

\subsection{Maximal subgroups}
In this subsection, we define and study maximal subgroups of a disemigroup. We show that these arise as ${\mathcal H}$-classes containing idempotents, generalizing the corresponding classical result for semigroups.

\begin{definition} (Maximal subgroups of a disemigroup) Let $(S; \bop,\cop)$ be a disemigroup. We call a subset $G\subseteq S$ a {\em subgroup} of $S$ if it is an undirected subdisemigroup and $(G;\bop) = (G;\cop)$ is a group\footnote{We then identify the undirected disemigroup $(G;\bop,\cop)$ with the group $(G;\bop) = (G;\cop)$.}. We say that $G$ is a {\em maximal subgroup} if it is not properly contained in any other subgroup of $S$.
\end{definition}

The notion of a (maximal) subgroup of a disemigroup generalizes that of a (maximal) subgroup of a semigroup. The definition implies that the identity element of any subgroup of $S$ is an idempotent (with respect to both of the operations).

\begin{theorem}\label{thm:max_subgroups}
Let $S$ be a disemigroup.
\begin{enumerate}
\item If $e\in S$ is an idempotent, the operations $\bop$ and $\cop$ coincide on $H_e = H_e^{\bop}\cap H_e^{\cop}$, making $H_e$ a group with identity $e$.
This group is the maximum subgroup of $S$ with identity $e$ and a maximal subgroup of $S$. It is also a subgroup of both $(H_e^{\bop};\bop)$ and $(H_e^{\cop};\cop)$. 
\item Every maximal subgroup of $S$ coincides with  $H_e$ for some $e\in E(S)$. \end{enumerate}
\end{theorem}

\begin{proof}
(1) Let $e\in E(S)$. By Proposition~\ref{prop:reg22}(3), we have $H_e=H_e^{\bop}\cap H_e^{\cop}$.
Furthermore, Theorem~\ref{thm:miller_clifford} implies that for $x,y\in H_e$ we have $x\bop y=x\cop y\in H_e$.
Thus $(H_e;\bop,\cop)$ is an undirected disemigroup. By Proposition~\ref{prop:idempotent_RL}, $e$ is its identity
element. Moreover, by Theorem~\ref{thm:location_inv}(3), every $x\in H_e$ has a strong inverse $x'\in H_e$ such that
$$
x\bop x'=x\cop x'=e=x'\bop x=x'\cop x.
$$
It follows that $H_e$ is a group with identity $e$ and a subgroup of both $H_e^{\bop}$ and $H_e^{\cop}$.

Suppose that $G$ is a subgroup of $S$ with identity $e$. Then $G\subseteq H_e^{\bop}\cap H_e^{\cop}=H_e$, which
yields both statements about the maximality of $H_e$.

(2) Let $G$ be a maximal subgroup of $S$ with identity $e$. By part (1), $G\subseteq H_e$, whence $G=H_e$ by maximality
of $G$.
\end{proof}

The following statement generalizes~\cite[Proposition~2.3.6]{Howie95}.

\begin{proposition}
Let $e,f\in E(S)$ be such that $e\mathrel{\mathcal D}f$. Then the groups $H_e$ and $H_f$ are isomorphic.
\end{proposition}

\begin{proof}
Let $a\in R_e\cap L_f$ and $c\in R_f\cap L_e$. Theorem~\ref{thm:location_inv}(3) ensures that we can find
$b\in V^s(a)\cap H_c$ such that $a\bop b=a\cop b=e$ and $b\bop a=b\cop a=f$.

The composition $\varphi\colon H_e\to H_f$ of the bijections $\lambda_b|_{H_e}\colon H_e\to H_b$ and
$\rho_a|_{H_b}\colon H_b\to H_f$ provided by Theorem~\ref{thm:green} is given by $\varphi(x)=(b\cop x)\bop a$. This rewrites to
$$
\varphi(x)=(b\cop(e\bop x))\bop a
=(b\cop e)\bop x\bop a=b\bop x\bop a.
$$
Using this, for $x,y\in H_e$, we have
$$
\begin{aligned}
\varphi(x)\bop\varphi(y)
 &=b\bop x\bop(a\bop b)\bop y\bop a\\
 &=b\bop x\bop e\bop y\bop a\\
 &=b\bop(x\bop y)\bop a=\varphi(x\bop y).
\end{aligned}
$$
Thus $\varphi$ is a group isomorphism.
\end{proof}

From Proposition~\ref{prop:group_iso}(2) we know that, for  $e\in E(S)$, the map
$\varphi\colon (H_e^{\bop};\bop)\to(H_e^{\cop};\cop)$, $\varphi(x)=x\cop e$, is a group isomorphism.
In view of Proposition~\ref{prop:idempotent_RL}, we have 
$$
H_e=H_e^{\bop}\cap H_e^{\cop}
=\{x\in H_e^{\bop}:\varphi(x)=x\}.
$$
The following example shows that, for every group $G$ and every subgroup $K$ of $G$, there exist a disemigroup $S$,
an idempotent $e\in S$ and a group isomorphism $\psi\colon G\to H_e^{\bop}$ such that $\psi(K)=H_e$.

\begin{example}\label{ex:groups}
Let $S=I\times G$ be the generalized digroup from Example~\ref{eq:gen_digroup}. Recall that the operations on $S$ are given by
$$
(i,g)\cop(j,h)=(g\cdot j,gh)
\quad\text{and}\quad
(i,g)\bop(j,h)=(i,gh).
$$
As in Example~\ref{ex:gen_digroup2}, we identify $\Q(S)$ with $G$ and write $\pi(i,g)=g$.
Let $e=(i,1)$. Proposition~\ref{prop:group_iso}(1) and its dual imply that the maps
\begin{align*}
G &\to H_e^{\bop},\quad g\mapsto(i,g),\\
G &\to H_e^{\cop},\quad g\mapsto(g\cdot i,g)
\end{align*}
are group isomorphisms. Denoting by $G_i=\{g\in G:g\cdot i=i\}$ the stabilizer
of $i\in I$, we have
$$
H_e=H_e^{\bop}\cap H_e^{\cop}
=\{(i,g):g\in G_i\}.
$$
Thus the first of the above isomorphisms restricts to an isomorphism from $G_i$ onto $H_e$.

In the special case where $I=G/K$ is the set of left cosets of a subgroup $K\leq G$, equipped with its natural left
$G$-action, the stabilizer of the coset $K$ is $K$. Hence, for $e=(K,1)$, we have $H_e=\{(K,k):k\in K\}\simeq K$.
\end{example}

The following example shows that maximal subgroups of different $\mathcal D$-classes contained in $D_e^{\bop}\cap D_e^{\cop}$ need not be isomorphic, even if $e$ is an idempotent.

\begin{example}\label{ex:two_components}
In Example~\ref{ex:groups}, take $G=\{1,s\}$ with $s^2=1$. Suppose that $G$ acts on $I=\{p,q,r\}$ by $s\cdot p=p$,
$s\cdot q=r$ and $s\cdot r=q$. Both $\mathcal D^{\bop}$ and $\mathcal D^{\cop}$ are universal relations on $S$. It is easy to check that $S$ has two $\mathcal D$-classes, namely $D=\{p\}\times G$ and $D'=\{q,r\}\times G$.
Since $G_p=G$ and $G_q=G_r=\{1\}$, Example~\ref{ex:groups} implies that the maximal subgroups of $D$ are isomorphic
to $G$, whereas those of $D'$ are trivial.
\end{example}

\subsection{Maximal generalized subdigroups}
In the previous subsection we have seen that the maximal subgroups of a disemigroup $S$ coincide with the intersections
$L_e^{\cop}\cap R_e^{\bop}$, where $e\in E(S)$. It is natural to ask if the  intersections
$L_e^{\bop}\cap R_e^{\cop}$, where $e\in E(S)$, are also of any significance for the structure of $S$. The aim of this subsection is to answer this question in the affirmative by showing that these are precisely the maximal generalized subdigroups of~$S$.

\begin{definition} (Maximal generalized subdigroups)
Let $(S;\bop,\cop)$ be a disemigroup and $T\subseteq S$ be a $(\bop,\cop)$-subalgebra of $S$. We call  $T$  a
{\em generalized subdigroup} of $S$ if $(T;\bop,\cop)$ is a generalized digroup. We say that a generalized subdigroup
$T$ of $S$ is {\em maximal} if it is not properly contained in any other generalized subdigroup of~$S$.
\end{definition}

To proceed, we first extend the notion of a local submonoid
of a semigroup to the setting of disemigroups.

\begin{lemma}\label{lem:aux13o}
Let $S$ be a disemigroup, $e\in E(S)$ and put $T_e=e\cop S\bop e$. Then $T_e$ is a $(\bop,\cop)$-subalgebra
of $S$ and $(T_e;e)$ is a dimonoid. Moreover,
$$
T_e=\{a\in S:e\cop a=a=a\bop e\}.
$$
\end{lemma}

\begin{proof}
Due to (D3), $T_e$ is well defined. It is easy to check that $T_e$ is closed under both of the operations and is thus a
$(\bop,\cop)$-subalgebra of $S$. If $a=e\cop s\bop e\in T_e$, then
$$
e\cop a=e\cop((e\cop s)\bop e)=(e\cop(e\cop s))\bop e=((e\cop e)\cop s)\bop e=a
$$
and
$$
a\bop e=((e\cop s)\bop e)\bop e=(e\cop s)\bop(e\bop e)=a.
$$
Hence $(T_e;e)$ is a dimonoid and $T_e\subseteq\{a\in S:e\cop a=a=a\bop e\}$.
Conversely, if $a\in S$ satisfies the equalities $e\cop a=a=a\bop e$, then $a=e\cop a\bop e\in T_e$. It follows that $T_e=\{a\in S\colon e\cop a=a=a\bop e\}$.
\end{proof}

We call the dimonoid $T_e=e\cop S\bop e$ the {\em local subdimonoid} of $S$ with bar-unit $e$. 

For $e\in E(S)$, put $M_e=L_e^{\bop}\cap R_e^{\cop}$. Since $e$ is an idempotent and in view of Lemma~\ref{lem:regular_coincide}, we have
$$
M_e\subseteq\mathrm{Reg}_{\bop}(S)\cap
\mathrm{Reg}_{\cop}(S)=\Reg(S).
$$
From Proposition~\ref{prop:weak_lu}(2) and its dual it follows that $M_e$ is precisely the regular part of the inverse image under $\pi$ of the ${\mathcal H}$-class $H_{\pi(e)}$, that is, $M_e=\Reg(S)\cap\pi^{-1}(H_{\pi(e)})$.

\begin{theorem}\label{thm:subdigroups}
Let $S$ be a disemigroup, $e\in E(S)$ and put $M_e=L_e^{\bop}\cap R_e^{\cop}$. Then:
\begin{enumerate}
\item
$M_e=T_e\cap\pi^{-1}(H_{\pi(e)})
=\{a\in T_e:b\bop a=e=a\cop c
\text{ for some }b,c\in T_e\}$.
\item $M_e$ is the maximum generalized subdigroup of $S$
containing $e$ and a maximal generalized subdigroup of $S$.
\item Every maximal generalized subdigroup of $S$ coincides
with $M_f$ for some $f\in E(S)$.
\item $M_e\cap L_e^\cop=H_e^\cop$ and
$M_e\cap R_e^\bop=H_e^\bop$.
Moreover,
$H_e=H_e^{\bop}\cap H_e^{\cop}\subseteq M_e$.
\end{enumerate}
\end{theorem}

\begin{proof}
(1) Put $X=\{a\in T_e:b\bop a=e=a\cop c \text{ for some }b,c\in T_e\}$.
We prove  the inclusions
$$
M_e\subseteq T_e\cap\pi^{-1}(H_{\pi(e)})
\subseteq X\subseteq M_e.
$$

Since $a\bop e=a=e\cop a$ for all $a\in M_e$, we have $a=e\cop a\bop e\in T_e$. Thus $M_e\subseteq T_e\cap\pi^{-1}(H_{\pi(e)})$.

We now prove the inclusion $T_e\cap\pi^{-1}(H_{\pi(e)})\subseteq X$. Let $a\in T_e\cap\pi^{-1}(H_{\pi(e)})$ and let $x\in S$
be such that $\pi(x)=\pi(a)^{-1}$, where $\pi(a)^{-1}$ is the inverse of $\pi(a)$ in the group $H_{\pi(e)}$. Since $\pi(e\cop x\bop e)=\pi(x)$, replacing $x$ by $e\cop x\bop e$, we may assume that $x\in T_e$. Put $b=e\bop x$ and $c=x\cop e$. Then $b,c\in T_e$. Since $\pi(x\bop a)=\pi(a\cop x)=\pi(e)$, we have
$$
b\bop a=e\bop(x\bop a)=e\bop e=e
$$
and, dually, $a\cop c=e$. Hence $a\in X$.

Finally, to prove the inclusion $X\subseteq M_e$, let $a\in X$ and $b,c\in T_e$ satisfy $b\bop a=e=a\cop c$. Since also $a\bop e=a=e\cop a$, it follows that $a\in L_e^\bop\cap R_e^\cop=M_e$.

(2) First, $M_e=T_e\cap\pi^{-1}(H_{\pi(e)})$ is a subdisemigroup of $T_e$. The proof of part (1) shows that every element of $M_e$ is left $\bop$-invertible and right $\cop$-invertible in $M_e$ with respect to the bar-unit $e$. Hence $M_e$ is a generalized digroup by
\cite[Proposition~1.1]{Liu04}.

Let $U$ be any generalized subdigroup of $S$ containing $e$. Since $E(U)$ is the set of bar-units of $U$,
we have $e\cop a=a=a\bop e$ for all $a\in U$, whence $U\subseteq T_e$. As every $a\in U$ has a left $\bop$-inverse and a right
$\cop$-inverse relative to $e$, part (1) implies that $U\subseteq M_e$.

(3) Suppose that $U$ is a maximal generalized subdigroup of $S$ with a bar-unit $f$. Then $f$ is an idempotent and
$U\subseteq M_f$. Thus $U=M_f$ by maximality of $U$.

(4) In view of Proposition~\ref{prop:reg22}(1), we have
$$
M_e\cap L_e^\cop
=L_e^\bop\cap R_e^\cop\cap L_e^\cop
=R_e^\cop\cap L_e^\cop=H_e^\cop.
$$
Dually, we have $M_e\cap R_e^\bop=H_e^\bop$. Finally, $H_e=H_e^{\bop}\cap H_e^{\cop}\subseteq M_e$ by Proposition~\ref{prop:reg22}(3).
\end{proof}

\section{Regular and inverse disemigroups}\label{s:reg_inv}
Regular and inverse disemigroups, defined and discussed in this section, are generalizations of regular and inverse semigroups. For background on regular and inverse semigroups, we refer the reader to Howie \cite{Howie95}, and for more extensive background on inverse semigroups to Lawson~\cite{Lawson25}.

\subsection{Regular disemigroups}
\begin{definition}\label{def:reg_dis} (Regular disemigroups)
A disemigroup $S$ will be called {\em regular} if all its elements are regular, that is, if $S={\mathrm{Reg}}(S)$.
\end{definition}

In view of Theorem~\ref{thm:char_reg_D}, a disemigroup is regular if and only if all its ${\mathcal D}$-classes are regular.
Moreover, Propositions~\ref{prop:reg2} and~\ref{prop:reg_inverses} imply the following.

\begin{proposition}\label{prop:reg_id}
Let $S$ be a regular disemigroup and $a\in S$. Then:
\begin{enumerate}
\item $E(S)=E_{\bop}(S)=E_{\cop}(S)$;
\item $V(a)=V_{\bop}(a)=V_{\cop}(a)
=\pi^{-1}(V(\pi(a)))$.
\end{enumerate}
\end{proposition}

Furthermore, in view of Theorem~\ref{thm:subdigroups} and Proposition~\ref{prop:idemp1}(1), the maximal generalized subdigroups of a regular disemigroup $S$ are precisely of the form
$\pi^{-1}(G)$, where $G$ is a maximal subgroup of $\Q(S)$.

In the following propositions we provide several useful characterizations and properties of regular disemigroups.

\begin{proposition}\label{prop:reg_green1}
Let $S$ be a regular disemigroup and $a,b\in S$. Then:
\begin{enumerate}
\item $a\mathrel{\mathcal L^\bop}b
\Longleftrightarrow \pi(a)\mathrel{\mathcal L}\pi(b)$;
\item $a\mathrel{\mathcal R^\cop}b
\Longleftrightarrow \pi(a)\mathrel{\mathcal R}\pi(b)$;
\item $a\mathrel{\mathcal D^\bop}b
\Longleftrightarrow \pi(a)\mathrel{\mathcal D}\pi(b)
\Longleftrightarrow a\mathrel{\mathcal D^\cop}b$;
\item $a\mathrel{\mathcal J^\bop}b
\Longleftrightarrow \pi(a)\mathrel{\mathcal J}\pi(b)
\Longleftrightarrow a\mathrel{\mathcal J^\cop}b$.
\end{enumerate}
\end{proposition}

\begin{proof}
(1) and (2) follow from Proposition~\ref{prop:weak_lu}(2) and its dual. In parts (3) and (4), we prove only the first equivalence,
the second one following dually.

(3) Clearly, $a\mathrel{\mathcal D^\bop}b$ implies that $\pi(a)\mathrel{\mathcal D}\pi(b)$.
Conversely, suppose that $\pi(a)\mathrel{\mathcal D}\pi(b)$ and let $q\in L_{\pi(a)}\cap R_{\pi(b)}$.
In view of Corollary~\ref{cor:green_bijections}, there is $c\in R_b^\bop$ such that $\pi(c)=q$.
It follows from part (1) that $a\mathrel{\mathcal L^\bop}c\mathrel{\mathcal R^\bop}b$,
whence $a\mathrel{\mathcal D^\bop}b$. 

(4) Clearly, $a\mathrel{\mathcal J^\bop}b$ implies that
$\pi(a)\mathrel{\mathcal J}\pi(b)$. Conversely, suppose that $\pi(a)\mathrel{\mathcal J}\pi(b)$
and let $u,v\in S^1$ satisfy $\pi(a)=\pi(u)\pi(b)\pi(v)$. Since $a$ is regular, there is $x\in S$ such that $a=a\bop x\bop a$. Bearing in mind that $\pi(a)=\pi(u\bop b\bop v)$, we obtain
$$
a=a\bop x\bop a=a\bop x\bop u\bop b\bop v.
$$
It follows that $a\in S^1\bop b\bop S^1$. Similarly, $b\in S^1\bop a\bop S^1$, whence
$a\mathrel{\mathcal J^\bop}b$. 
\end{proof}

\begin{corollary}\label{cor:reg_green2}
Let $S$ be a regular disemigroup. Then
$$
{\mathcal L}^\bop\circ{\mathcal R}^\cop
={\mathcal R}^\cop\circ{\mathcal L}^\bop
={\mathcal D}^\bop={\mathcal D}^\cop.
$$
\end{corollary}

\begin{proof}
In view of Proposition~\ref{prop:reg_green1}(3), we have $\mathcal D^\bop=\mathcal D^\cop$. Applying Proposition~\ref{prop:reg22}(1), we obtain
$$
\mathcal D^\bop
=\mathcal L^\bop\circ\mathcal R^\bop
\subseteq\mathcal L^\bop\circ\mathcal R^\cop
\subseteq\mathcal D^\bop\circ\mathcal D^\cop
=\mathcal D^\bop.
$$
Thus $\mathcal L^\bop\circ\mathcal R^\cop=\mathcal D^\bop$ and, by symmetry,
$\mathcal R^\cop\circ\mathcal L^\bop=\mathcal D^\bop$.
\end{proof}

We proceed with a characterization of when a regular disemigroup is  undirected.

\begin{corollary}
A regular disemigroup $S$ is undirected if and only if
$\mathcal L^\bop\subseteq\mathcal L^\cop$ or, equivalently, $\mathcal R^\cop\subseteq\mathcal R^\bop$.
\end{corollary}

\begin{proof}
Suppose that $\mathcal L^\bop\subseteq\mathcal L^\cop$ and let $a,b\in S$ be such that $\pi(a)=\pi(b)$.
In view of Proposition~\ref{prop:reg_green1}(1), $a\mathrel{\mathcal L^\bop}b$ and hence $a\mathrel{\mathcal L^\cop}b$ by assumption. Since $\pi$ is injective on $L_a^\cop$ by the dual of Corollary~\ref{cor:green_bijections}, we have $a=b$. Thus $\pi$ is injective, so $S$ is undirected. The converse is immediate. The other equivalence follows dually.
\end{proof}

We now characterize regularity of a disemigroup in terms of regularity of its semigroup reducts.

\begin{proposition}
Let $S$ be a disemigroup. The following statements are equivalent:
\begin{enumerate}
\item $S$ is regular;
\item the semigroups $(S; \bop)$ and $(S; \cop)$ are regular;
\item the semigroup $(S;\bop)$ is regular and ${\mathcal D}^\bop\subseteq{\mathcal D}^\cop$;
\item the semigroup $(S;\cop)$ is regular and ${\mathcal D}^\cop\subseteq{\mathcal D}^\bop$.
\end{enumerate}
\end{proposition}

\begin{proof}
The equivalence $(1)\Leftrightarrow(2)$ follows from Lemma~\ref{lem:regular_coincide}, while the implications
$(2)\Rightarrow(3)$ and $(2)\Rightarrow(4)$ follow from Corollary~\ref{cor:reg_green2}.

$(3)\Rightarrow(2)$
Suppose that (3) holds and let $D$ be a $\mathcal D^\cop$-class of $S$. Then $D$ is a union of $\mathcal D^\bop$-classes
and hence contains a $\bop$-idempotent $e$. In view of Proposition~\ref{prop:idemp1}(2),
$e\cop e\in E(S)\cap L_e^\bop\subseteq D$. Thus every $\mathcal D^\cop$-class contains an idempotent,
so $(S;\cop)$ is regular. The implication $(4)\Rightarrow(2)$ follows dually.
\end{proof}

Clearly, if $S$ is a regular disemigroup, then $\Q(S)$ is a regular semigroup. The converse does not hold in general, even if one of the semigroup reducts of $S$ is regular, as the following example shows.

\begin{example}\label{ex:reg_d14}
Let $S$ be the disemigroup of Example~\ref{eq:null}, with $|S|>1$. Then $|\Q(S)|=1$, so $\Q(S)$ is regular.
Moreover, $(S;\bop)$ is a left zero semigroup and hence is regular. However, for $a\in S\setminus\{z\}$ and
$x\in S$, we have $a\cop x\cop a=z\ne a$. Thus $S$ is not regular.
\end{example}

\subsection{Inverse disemigroups}
Recall that a semigroup is called {\em inverse} if each of its elements
has a unique inverse. We now extend this notion to disemigroups. 

\begin{definition} (Inverse disemigroups)
A disemigroup $S$ is called {\em inverse} if every element has a unique strong inverse, that is, $|V^s(a)|=1$
for all $a\in S$. We denote the strong inverse of $a$ by $a^{-1}$.
\end{definition}

Clearly, every inverse disemigroup is regular.

The next theorem provides a characterization of inverse disemigroups in terms of Green's relations $\mathcal L$
and $\mathcal R$, extending a classical characterization of inverse semigroups, see \cite[Theorem~5.1.1]{Howie95}.

\begin{theorem}\label{thm:inverse_char1}
A disemigroup $S$ is inverse if and only if each of its $\mathcal L$-classes and each of its $\mathcal R$-classes
contains a unique idempotent.
\end{theorem}

\begin{proof}
Suppose that $S$ is inverse. In view of Theorem~\ref{thm:location_inv}(1), every $\mathcal L$-class and every $\mathcal R$-class contains an idempotent. Let $e,f\in E(S)$ satisfy $e\mathrel{\mathcal R}f$. Then $e\bop f=e\cop f=f$ and $f\bop e=f\cop e=e$ by Proposition~\ref{prop:idempotent_RL}. Consequently, $e\bop f\bop e=e\cop f\cop e=e$ and $f\bop e\bop f=f\cop e\cop f=f$. It follows that $e,f\in V^s(e)$, so $e=f$. Therefore, every $\mathcal R$-class of $S$ contains
a unique idempotent. The argument for $\mathcal L$-classes is dual.

Conversely, suppose that every $\mathcal L$-class and every $\mathcal R$-class of $S$ contains a unique idempotent.
Then $S$ is regular by Theorem~\ref{thm:char_reg_D}. Let $a\in S$. In view of Proposition~\ref{prop:regular6o}, $V^s(a)\ne\varnothing$. Suppose that $b,c\in V^s(a)$. Theorem~\ref{thm:location_inv}(1) implies that
$a\bop b$ and $a\bop c$ are idempotents in $R_a$, whereas $b\cop a$ and $c\cop a$ are idempotents in $L_a$.
The assumption yields $a\bop b=a\bop c$ and $b\cop a=c\cop a$. It follows that
$$
b=b\cop a\bop b
=c\cop a\bop b
=c\cop a\bop c=c,
$$
which completes the proof.
\end{proof}

Let $S$ be an inverse disemigroup and $a\in S$. We denote the unique idempotents in $L_a$ and $R_a$
by $\dom(a)$ and $\ran(a)$, respectively. In view of Theorem~\ref{thm:location_inv}(1), we have
$$
a^{-1}\bop a=a^{-1}\cop a={\mathsf d}(a)
\quad\text{and}\quad
a\bop a^{-1}=a\cop a^{-1}={\mathsf r}(a).
$$
We proceed to another useful characterization of inverse disemigroups.

\begin{proposition}\label{prop:inv_quotient}
A regular disemigroup $S$ is inverse if and only if the semigroup $\Q(S)$ is inverse.
\end{proposition}

\begin{proof}
In view of Corollary~\ref{cor:green_bijections}, for each $\mathcal R$-class $R$ of $S$, the map $\pi$
restricts to a bijection of $R$ onto the $\mathcal R$-class $\pi(R)$ of $\Q(S)$. Proposition~\ref{prop:reg2} ensures that this bijection maps $E(R)$ onto $E(\pi(R))$. Therefore, $R$ has a unique idempotent if and only if $\pi(R)$ has a unique idempotent. A similar conclusion for $\mathcal L$-classes follows dually. The statement now follows from Theorem~\ref{thm:inverse_char1} and the fact that $\Q(S)$ is inverse if and only if every $\mathcal L$-class and every $\mathcal R$-class of $\Q(S)$ contains a unique idempotent.
\end{proof}

Example~\ref{ex:reg_d14} shows that the assumption that $S$ is regular in Proposition~\ref{prop:inv_quotient} cannot be dropped.

\begin{corollary}\label{cor:gen_disem3}
Every generalized digroup is an inverse disemigroup.
\end{corollary}

\begin{proof}
Let $S$ be a generalized digroup and $e$ a bar-unit of $S$. In view of Theorem~\ref{thm:subdigroups}(2), we have
$S=M_e\subseteq\Reg(S)$, so $S$ is regular. Since $\Q(S)$ is a group (see Example~\ref{ex:gen_digroup2}),
Proposition~\ref{prop:inv_quotient} implies that $S$ is inverse.
\end{proof}

It is immediate that $\pi(a^{-1})=\pi(a)^{-1}$ for every element $a$ of an inverse disemigroup $S$. Furthermore, Propositions~\ref{prop:reg_id}(2) and~\ref{prop:inv_quotient} yield the following description of the set of (not necessarily strong) inverses of $a$.

\begin{corollary}\label{cor:common_inverses}
Let $S$ be an inverse disemigroup and $a\in S$. Then 
$$
V(a) = \{b\in S\colon \pi(b)=\pi(a)^{-1}\}
=\pi^{-1}(\pi(a)^{-1}).
$$
\end{corollary}

The following result generalizes the well-known fact that a semigroup is inverse if and only if it is regular and its idempotents
commute~\cite[Theorem~1.1.5]{Higgins92}.

\begin{theorem}\label{thm:idem_commute}
A disemigroup $S$ is inverse if and only if it is regular and $e\bop f=f\cop e$ for all $e,f\in E(S)$.
\end{theorem}

\begin{proof}
Suppose first that $S$ is inverse. Then $S$ is regular and $\Q(S)$ is an inverse semigroup by Proposition~\ref{prop:inv_quotient}.
Let $e,f\in E(S)$. Since $\pi(e)$ and $\pi(f)$ are commuting idempotents, we have
$$
\pi(e\bop f)=\pi(f\cop e\bop f)=\pi(f\cop e).
$$
Applying Proposition~\ref{prop:weak_lu}(1) and its dual, we obtain
$$
e\bop f=f\cop e\bop f=f\cop e,
$$
as required.

Conversely, suppose that $S$ is regular and $e\bop f=f\cop e$ for all $e,f\in E(S)$. In view of Proposition~\ref{prop:idemp1}(1),
the idempotents of $\Q(S)$ commute. Since $\Q(S)$ is regular, it is inverse, so $S$ is inverse by Proposition~\ref{prop:inv_quotient}.
\end{proof}

The following result extends \cite[Theorem~5.1.4]{Howie95} to disemigroups.

\begin{proposition}\label{prop:inv_morphism}
Let $S$ be an inverse disemigroup, $T$ a disemigroup and $\varphi\colon S\to T$ a surjective $(\bop,\cop)$-morphism. Then $T$ is an inverse disemigroup and $\varphi(a^{-1})=\varphi(a)^{-1}$ for all $a\in S$.
\end{proposition}

\begin{proof}
Since $S$ is regular, so is $T$. Furthermore, $\varphi$ induces a surjective semigroup
morphism $\Q(S)\to\Q(T)$. Since $\Q(S)$ is an inverse semigroup, so is $\Q(T)$
by \cite[Theorem~5.1.4]{Howie95}. Thus $T$ is inverse by Proposition~\ref{prop:inv_quotient}.
Finally, since $\varphi(a^{-1})$ is a strong inverse of $\varphi(a)$, the required equality follows from the uniqueness of strong inverses in $T$.
\end{proof}

Consequently, every $(\bop,\cop)$-congruence on an inverse disemigroup is a $(\bop,\cop,{}^{-1})$-congruence and, moreover, every $(\bop,\cop)$-morphism between inverse disemigroups preserves the unary operation $a\mapsto a^{-1}$.

We conclude this subsection by showing that requiring uniqueness of inverses, rather than strong inverses, in the definition of an inverse disemigroup would yield  the class of inverse semigroups.

\begin{proposition}\label{prop:undirected}
Let $S$ be a disemigroup. Then $|V(a)|=1$ for every $a\in S$ if and only if $S$ is undirected and $(S;\bop)$ is an inverse semigroup.
\end{proposition}

\begin{proof}
Suppose that $|V(a)|=1$ for every $a\in S$. In view of Proposition~\ref{prop:regular6o},
$\varnothing\ne V^s(a)\subseteq V(a)$ for every $a\in S$, so $S$ is inverse. Applying Corollary~\ref{cor:common_inverses}, we obtain
$$
\pi^{-1}(\pi(a))=V(a^{-1})=\{a\}
$$
for every $a\in S$. It follows that $\pi$ is injective, whence the operations $\bop$ and $\cop$ coincide. Thus $S$ is undirected and
$(S;\bop)$ is an inverse semigroup.

The converse implication is immediate.
\end{proof}

\subsection{The varieties of inverse disemigroups and generalized digroups} \label{subs:varieties}
 Let $S$ be an inverse disemigroup. Adding the unary operation $a\mapsto a^{-1}$ of taking a strong inverse to the signature, we can view $S$ as an algebra of the signature $(\bop,\cop,^{-1})$ of type $(2,2,1)$. 
\begin{theorem}\label{thm:variety}
Inverse disemigroups form a variety in the signature \mbox{$(\bop,\cop, ^{-1})$} of type $(2,2,1)$. It is defined by the identities defining the variety of disemigroups, together with the following identities:
\begin{align}
(x^{-1})^{-1}&=x,
\label{eq:inv}\\
x\bop x^{-1}\bop x&=x,
\quad
x\cop x^{-1}\cop x=x,
\label{eq:reg}\\
x\bop x^{-1}&=x\cop x^{-1},
\label{eq:inv1}\\
(x\bop x^{-1})\bop(y\bop y^{-1})
&=(y\bop y^{-1})\cop(x\bop x^{-1}).
\label{eq:com}
\end{align}
\end{theorem}

\begin{proof}
Suppose first that $S$ is an inverse disemigroup. Since $x^{-1}\in V^s(x)$, identities \eqref{eq:inv}, \eqref{eq:reg} and
\eqref{eq:inv1} hold. The elements $x\bop x^{-1}$ and $y\bop y^{-1}$ are idempotents by Theorem~\ref{thm:location_inv}(1), so \eqref{eq:com} follows from Theorem~\ref{thm:idem_commute}. 

Conversely, suppose that $(S; \bop,\cop)$ is a disemigroup with the unary operation $^{-1}$ such that all the stated identities hold. Let $x\in S$. It follows from \eqref{eq:inv}--\eqref{eq:inv1} that $x^{-1}\in V^s(x)$. In particular, $S$ is regular.

To complete the proof, we first show that $e^{-1}=e$ for every $e\in E(S)$. Applying identities \eqref{eq:inv}--\eqref{eq:com}, we obtain
$$
e^{-1}=(e^{-1}\bop e)\bop(e\bop e^{-1})
=(e\bop e^{-1})\cop(e^{-1}\bop e)
=e\cop e^{-1}\cop e^{-1}\cop e.
$$
Since $e$ is an idempotent, we have $e\cop e^{-1}=e^{-1}=e^{-1}\cop e$, whence $e=e\cop e^{-1}\cop e=e^{-1}$. Thus, for all $e,f\in E(S)$, identity~\eqref{eq:com} yields $e\bop f=f\cop e$. By Theorem~\ref{thm:idem_commute}, $S$ is inverse.
\end{proof}

\begin{remark}
Either of the two identities in \eqref{eq:reg} can be omitted. Indeed, applying \eqref{eq:inv1} to $x^{-1}$ and using \eqref{eq:inv}, we obtain $x^{-1}\cop x=x^{-1}\bop x$. In view of~(D3) and \eqref{eq:inv1}, we also have:
$$
x\cop(x^{-1}\cop x)
=x\cop(x^{-1}\bop x)
=(x\cop x^{-1})\bop x
=(x\bop x^{-1})\bop x.
$$    
\end{remark}

We now describe how the inverse semigroup identity $(xy)^{-1} = y^{-1}x^{-1}$ generalizes to inverse disemigroups.

\begin{proposition}\label{prop:id_di_inv}
An inverse disemigroup satisfies  the following identities:
\begin{equation}\label{eq:diinv}
(x\bop y)^{-1}=y^{-1}\cop x^{-1},
\quad
(x\cop y)^{-1}=y^{-1}\bop x^{-1}.
\end{equation}
\end{proposition}

\begin{proof}
We prove the first identity. Put $a=x\bop y$ and $b=y^{-1}\cop x^{-1}$. Since $\pi(b)=\pi(y)^{-1}\pi(x)^{-1}=\pi(a)^{-1}$,
Corollary~\ref{cor:common_inverses} implies that $b\in V(a)$. Furthermore, applying (D3) and the definition of a strong
inverse, we obtain
$$
b\bop a=y^{-1}\cop(x^{-1}\bop x)\bop y
=y^{-1}\cop(x^{-1}\cop x)\bop y=b\cop a.
$$
In view of Lemma~\ref{lem:inv30}, we conclude that $b\in V^s(a)$, so $b=a^{-1}$ by the uniqueness of strong inverses.
The second identity follows dually.
\end{proof}
This proposition motivates the following notion of a di-involution on a disemigroup, which generalizes the notion of an involution on a semigroup.

\begin{definition} (Di-involution) Let $(S;\bop,\cop)$ be a disemigroup. A unary operation $^{-1}$ on $S$ will be called a {\em di-involution} provided that the following identities hold:
\begin{enumerate}
\item $(x^{-1})^{-1}=x$,
\item $(x\bop y)^{-1}=y^{-1}\cop x^{-1}$,
\item $(x\cop y)^{-1}=y^{-1}\bop x^{-1}$.
\end{enumerate}
\end{definition}

It is easy to see that in the presence of (1), identities (2) and (3) are equivalent.
Proposition~\ref{prop:id_di_inv} implies that the map $x\mapsto x^{-1}$ on an inverse disemigroup is a di-involution.

In view of Corollary~\ref{cor:gen_disem3}, generalized digroups form a subclass of inverse disemigroups.
We now characterize this class.
\begin{theorem}\label{thm:generalized1}
Let $S$ be an inverse disemigroup. The following statements are equivalent:
\begin{enumerate}
\item $S$ is a generalized digroup;
\item  $\Q(S)$ is a group;
\item $S$  satisfies either (or, equivalently, both) of the identities
\begin{equation}\label{eq:o12a}
(x\bop x^{-1})\cop y=y,
\quad
y\bop(x\bop x^{-1})=y.
\end{equation}
\end{enumerate}
\end{theorem}

\begin{proof}
$(1)\Rightarrow(3)$
Since the idempotents of $S$ coincide with its bar-units,
the identities \eqref{eq:o12a} hold.

$(3)\Rightarrow(2)$
In view of Proposition~\ref{prop:inv_morphism}, $\Q(S)$ is an inverse semigroup satisfying one of the identities in \eqref{eq:o12a}.
It follows that every idempotent of $\Q(S)$ is a left identity or every idempotent of $\Q(S)$ is a right identity.
Since the idempotents of $\Q(S)$ commute, $\Q(S)$ has a unique idempotent and is therefore a group.

$(2)\Rightarrow(1)$
Let $e\in E(S)$. Since $\Q(S)$ is a group, $H_{\pi(e)}=\Q(S)$. Hence
$$
M_e=\Reg(S)\cap\pi^{-1}(H_{\pi(e)})=S.
$$
It follows from Theorem~\ref{thm:subdigroups}(2) that $S$ is a generalized digroup.
\end{proof}

\begin{corollary}\label{cor:gd_variety}
Generalized digroups, considered in the signature $(\bop,\cop,{}^{-1})$, form a subvariety of the variety
of inverse disemigroups defined by either of the identities in~\eqref{eq:o12a}.
\end{corollary}

This corollary contrasts with \cite[Proposition~2]{ZPZ24}, which shows that generalized digroups do not form a variety
in the signature $(\bop,\cop)$.

It is worth highlighting that, while the left $\bop$-inverse $I_e(a)$ and the right $\cop$-inverse $J_e(a)$ of an
element $a$ of a generalized digroup $S$ are defined relative to a bar-unit $e$, the strong inverse $a^{-1}$
is  independent of the choice of a bar-unit. The following proposition establishes the connection between these three notions of an inverse.

\begin{proposition}\label{prop:generalized}
Let $S$ be a generalized digroup, $e\in E(S)$ and $a\in S$. Then:
\begin{enumerate}
\item $I_e(a)=e\bop a^{-1}$ and $J_e(a)=a^{-1}\cop e$;
\item 
$a^{-1}=I_e(a)\cop a\bop I_e(a)=J_e(a)\cop a\bop J_e(a)$;
\item 
$a^{-1}=I_{\dom(a)}(a) =J_{\ran(a)}(a)$.
\end{enumerate}
\end{proposition}

\begin{proof}
(1) The equalities $(e\bop a^{-1})\bop a=e\bop\dom(a)=e$ and
$a\cop(a^{-1}\cop e)=\ran(a)\cop e=e$ imply that
$I_e(a)=e\bop a^{-1}$ and $J_e(a)=a^{-1}\cop e$, as required.

(2) Applying part (1), (D1) and (D2) and bearing in mind that $e$ is a bar-unit, we obtain
$$
\begin{aligned}
I_e(a)\cop a\bop I_e(a)
&=(e\bop a^{-1})\cop a\bop(e\bop a^{-1})\\
&=(e\cop a^{-1})\cop a\bop(e\cop a^{-1})\\
&=a^{-1}\cop a\bop a^{-1}=a^{-1}.
\end{aligned}
$$
The second equality follows dually.

(3) These equalities follow from part (1) for
$e=\dom(a)$ and $e=\ran(a)$.
\end{proof}

\section{The free inverse disemigroup and the free generalized digroup}\label{s:free}

The aim of this section is to give  models of the free $X$-generated inverse disemigroup $FID(X)$ and the free $X$-generated generalized digroup $FGD(X)$ based on the Cayley graph $\Cay(FG(X), X)$ of the free $X$-generated group $FG(X)$, where $X$ is any nonempty set. The existence of these free objects is ensured by Theorem~\ref{thm:variety} and Corollary~\ref{cor:gd_variety}.

\subsection{The free inverse disemigroup}
In what follows we will denote the Cayley graph $\Cay(FG(X),X)$ by ${\mathcal G}_X$. As usual, let $X^{-1} = \{x^{-1}\colon x\in X\}$ be a disjoint copy of $X$. Vertices of the Cayley graph ${\mathcal G}_X$ are the elements of $FG(X)$, that is, reduced words over $X\cup X^{-1}$. We refer to the vertex $1$ as the {\em origin} of  ${\mathcal G}_X$. {\em Positive edges} of ${\mathcal G}_X$ are triples $(g,x,gx)$ where $g\in FG(X)$ and $x\in X$, and {\em negative edges} of ${\mathcal G}_X$ are triples $(gx,x^{-1},g)$ where $g\in FG(X)$ and $x\in X$. We denote the sets of positive and negative edges of ${\mathcal G}_X$ by $E_+$ and $E_-$, respectively, and the set of edges of ${\mathcal G}_X$ by $E({\mathcal G}_X) = E_+\cup E_-$.

There are mutually inverse maps $E_{+}\to E_{-}$ and $E_{-} \to E_{+}$, $e\mapsto e^{-1}$ given by 
$$
(g,x,gx)^{-1} = (gx,x^{-1},g) \quad {\text{and}} \quad (gx,x^{-1},g)^{-1} = (g,x,gx).
$$
If $e$ is an edge then $e^{-1}$ can be viewed as the same edge but traversed in the opposite direction.
We say that the vertex $g$ is the {\em source} $\alpha(e)$ of the edge $e=(g,x,gx)$, the vertex $\beta(e)=gx$ is the {\em target} of the edge $e$, and $\ell(e)=x$ is the {\em label} of $e$. Moreover, we put $\alpha(e^{-1}) = \beta(e)$, $\beta(e^{-1}) = \alpha(e)$ and $\ell(e^{-1}) = \ell(e)^{-1}$. We take the convention to write the edges as $e^1$ or $e^{-1}$ where $e\in E_{+}$. The edge $e^1$ is identified with $e$, whereas $e^{-1}$ is the inverse negative edge of $e$.

Edges $e,f \in E({\mathcal G}_X)$ are said to be {\em consecutive} if $\beta(e) = \alpha(f)$. A walk is a finite nonempty sequence of consecutive edges. We write a walk $\mathbf p$ as
$$
{\bf p} = e_1^{\varepsilon_1}\cdots e_n^{\varepsilon_n},
$$
where $e_i\in E_{+}$ and $\varepsilon_i\in\{\pm1\}$
for all $i$, and say that $\mathbf p$ traverses the edges
$e_1^{\varepsilon_1},\dots,e_n^{\varepsilon_n}$.
We also put $\alpha({\bf p}) = \alpha(e_1^{\varepsilon_1})$, $\beta({\bf p}) = \beta(e_n^{\varepsilon_n})$ and call ${\bf p}$ an $\alpha({\bf p})$--$\beta({\bf p})$ walk. We say that $n$ is the {\em length} of ${\bf p}$ and define
$$
\ell({\bf p}) = \ell(e_1)^{\varepsilon_1} \cdots \ell(e_n)^{\varepsilon_n} \in (X\cup X^{-1})^+
$$
to be the {\em label} of ${\bf p}$. The {\em inverse walk} of  ${\bf p}$ is defined as $
{\bf p}^{-1} = e_n^{-\varepsilon_n}\cdots e_1^{-\varepsilon_1}$. We call two walks in ${\mathcal G}_X$ {\em coterminal} if they have the same source and the same target.

We suppose that subgraphs of ${\mathcal G}_X$ are closed with respect to taking inverses of their edges. That is, if $\Gamma$ is a subgraph and $e$ is its edge, then $e^{-1}$ is also an edge of $\Gamma$. By $V(\Gamma)$ we denote the set of vertices of $\Gamma$, and by $E_+(\Gamma)$ and $E_{-}(\Gamma)$ the sets of positive and negative edges of $\Gamma$.
If ${\bf p}$ is a walk in ${\mathcal G}_X$, the graph $\langle {\bf p} \rangle$ {\em spanned} by ${\bf p}$ is defined as the smallest subgraph of ${\mathcal G}_X$ which contains all the edges traversed by ${\bf p}$.

The group $FG(X)$ acts on the sets of vertices and edges of ${\mathcal G}_X$ by left translation:
$$
\forall h\in FG(X)\colon \,\, h\cdot g = hg \quad {\text{and}} \quad h\cdot e = (h\alpha(e),\ell(e), h\beta(e)).
$$
We will write $he$ for $h\cdot e$. These actions induce the action of $FG(X)$ on the set of all subgraphs of ${\mathcal G}_X$ given by $g\cdot \Gamma = g\Gamma$.

We now define our geometric model. Let ${\mathcal X}$ be the set of all finite connected subgraphs of ${\mathcal G}_X$ with at least one edge which contain the origin. Moreover, we introduce the set
$$
\widetilde{X} = \{(\Gamma, e) \colon \Gamma \in {\mathcal X}, e \in E_{+}(\Gamma)\}.
$$
We view a pair $(\Gamma, e)\in \widetilde{X}$ as a graph $\Gamma$ with the marked positive edge $e$.

We put
$$
\Dis(X) = \{(\Gamma, g, e)\colon (\Gamma, e)\in {\widetilde{X}} {\text{ and }} g\in V(\Gamma)\}.
$$
On the set $\Dis(X)$ we define the binary operations $\bop$ and $\cop$, and the unary operation~$^{-1}$, as follows:
\begin{align*}
(\Gamma, g, e)  \bop (\Delta, h, f) & = (\Gamma \cup g\Delta, gh, e),\\
(\Gamma, g, e)  \cop (\Delta, h, f) & = (\Gamma \cup g\Delta, gh, gf),\\
(\Gamma, g, e)^{-1} & = (g^{-1}\Gamma, g^{-1},g^{-1}e).
\end{align*}

Let $x\in X$. By $\Gamma_x$ we denote the subgraph of ${\mathcal G}_X$ which has two vertices, $1$ and $x$, and one positive edge $(1,x,x)$ connecting these two vertices. We further put
$$\Inv(X) = \{(\Gamma, g)\colon \Gamma \in {\mathcal X} {\text{ and }} g\in V(\Gamma)\}
$$
and define a map $\pi\colon \Dis(X)\to \Inv(X)$ by $(\Gamma,g,e)\mapsto (\Gamma,g)$. Geometrically, the map $\pi$ forgets the marked edge $e$ in the triple $(\Gamma, g, e)$. It is well known that $\Inv(X)$ with the operations
\begin{equation}\label{eq:product2}
(\Gamma, g)(\Delta, h) = (\Gamma\cup g\Delta, gh)
\end{equation}
and 
$$
(\Gamma, g)^{-1} = (g^{-1}\Gamma, g^{-1})
$$provides a model of the free $X$-generated inverse semigroup $FIS(X)$ under the assignment map $x\mapsto (\Gamma_x,x)$.

It is routine to verify, either directly or using associativity of the multiplication \eqref{eq:product2}, that
the operations on $\Dis(X)$ are well-defined, that $\bop$ and $\cop$ are associative and satisfy (D1)--(D3), and that identities \eqref{eq:inv}--\eqref{eq:com} hold. We thus have the following statement.

\begin{proposition}\label{prop:geom_model}
The algebra $(\Dis(X);\bop, \cop, ^{-1})$ is an  inverse disemigroup. 
\end{proposition}

Note that the idempotents of $\Dis(X)$ are precisely the triples $(\Gamma,g,e)$ where $g=1$. 

To prove that $\Dis(X)$ is $X$-generated and to establish its universal property, we need some further preparation. 

Since the operation $^{-1}$ on an inverse disemigroup is a di-involution, we can rewrite any $(\bop,\cop,^{-1})$-term representing an element of $FID(X)$ as a $(\bop,\cop)$-term over the alphabet $X\cup X^{-1}$. That is why, as a convenient term algebra for $X$-generated inverse disemigroups we can use the free $(X\cup X^{-1})$-generated disemigroup $FD(X\cup X^{-1})$, equipped with the additional di-involution operation. We now describe this di-involutive disemigroup. Using Loday's result \cite{Loday01} recalled in Section \ref{subs:free_disem}, we can rewrite any element of $FD(X\cup X^{-1})$ in the form
\begin{equation}\label{eq:term}
x_1^{\varepsilon_1}\cop\cdots\cop x_{i-1}^{\varepsilon_{i-1}}\cop
x_i^{\varepsilon_i}\bop x_{i+1}^{\varepsilon_{i+1}}\bop\cdots\bop x_n^{\varepsilon_n},
\end{equation}
where $1\leq i\leq n$, and $x_j\in X$ and $\varepsilon_j\in\{\pm1\}$
for all $j=1,\ldots,n$.
It will be convenient for us to use also the following equivalent notation for the above term:
\begin{equation}\label{eq:term1}
x_1^{\varepsilon_1}\cdots x_{i-1}^{\varepsilon_{i-1}}\widehat{x_i}^{\varepsilon_i} x_{i+1}^{\varepsilon_{i+1}}\cdots x_n^{\varepsilon_n}.
\end{equation}
Here $\widehat{x_i}$ indicates the place in the term where we switch from the  operation $\cop$ to the operation $\bop$, which allows one to recover the term \eqref{eq:term}. The disemigroup $FD(X\cup X^{-1})$ is equipped with a natural di-involution $^{-1}$ whose application to the term \eqref{eq:term} results in the term
$$
x_n^{-\varepsilon_n}\cop\cdots\cop x_{i+1}^{-\varepsilon_{i+1}}\cop
x_i^{-\varepsilon_i}\bop x_{i-1}^{-\varepsilon_{i-1}}\bop\cdots\bop x_1^{-\varepsilon_1}.
$$
Equivalently, an application of $^{-1}$ to the term \eqref{eq:term1} results in the term
$$
x_n^{-\varepsilon_n}\cdots x_{i+1}^{-\varepsilon_{i+1}}\widehat{x_i}^{-\varepsilon_i} x_{i-1}^{-\varepsilon_{i-1}}\cdots x_1^{-\varepsilon_1}.
$$

The congruence $\upsilon$ on $FD(X\cup X^{-1})$, viewed as a congruence in the extended signature $(\bop,\cop,^{-1})$, projects $FD(X\cup X^{-1})$ onto the free semigroup $(X\cup X^{-1})^+$ with involution.

We now show that elements of $FD(X\cup X^{-1})$ are in bijection with spanning walks starting at the origin with a marked occurrence of $e$ or $e^{-1}$ in finite connected subgraphs of ${\mathcal G}_X$ with a marked positive edge $e$.

By a {\em marked walk} $({\bf p}, i)$, where $1\leq i\leq n$, we mean a walk ${\bf p} = e_1^{\varepsilon_1}\cdots e_n^{\varepsilon_n}$  in ${\mathcal G}_X$ with the $i$th traversed edge  marked, which we write as:
\begin{equation}\label{eq:walk}
({\bf p}, i) = e_1^{\varepsilon_1}\cdots e_{i-1}^{\varepsilon_{i-1}} \widehat{e_i}^{\varepsilon_i}e_{i+1}^{\varepsilon_{i+1}}\cdots e_n^{\varepsilon_n}.
\end{equation}
Note that ${\bf p}$ can traverse the edge $e_i$ or $e_i^{-1}$ several times, as we can have, for example, $e_j=e_i$ with $i\neq j$. As \eqref{eq:walk} suggests, we mark precisely one occurrence of $e_i$ or $e_i^{-1}$ in ${\bf p}$. Let $\Gamma$ be the graph spanned by ${\bf p}$, and mark the edge $e=e_i$ of $\Gamma$. We say that $({\bf p}, i)$ is a {\em marked spanning walk} in the marked graph $(\Gamma, e)$. If $e_i=e_j$ then $({\bf p}, j)$ is a marked spanning walk in the same marked graph $(\Gamma, e) = (\Gamma, e_j)$. We assign to $({\bf p},i)$ its {\em label}
$$
\ell({\bf p},i)=\ell(e_1)^{\varepsilon_1}\cdots \ell(e_{i-1})^{\varepsilon_{i-1}} \widehat{\ell(e_i)}^{\varepsilon_i}\ell(e_{i+1})^{\varepsilon_{i+1}}\cdots \ell(e_n)^{\varepsilon_n} \in FD(X\cup X^{-1}).
$$
It is immediate that $({\bf p},i)\mapsto \ell({\bf p},i)$ is a bijection between the pairs $({\bf p},i)$ with $\alpha({\bf p}) = 1$ and the elements of $FD(X\cup X^{-1})$. One can readily translate the operations $\bop,\cop$ and~$^{-1}$ from $FD(X\cup X^{-1})$ to the set of marked walks starting at the origin in ${\mathcal G}_X$.

If $S$ is an $X$-generated inverse disemigroup, there is a canonical surjective $(\bop,\cop,^{-1})$-morphism 
$FD(X\cup X^{-1})\to S$. We call the image of a term $t\in FD(X\cup X^{-1})$ in $S$ the {\em value} of $t$ in $S$ and denote it by $[t]_S$. 

The following is a consequence of the definitions.

\begin{lemma}\label{lem:rewrite} Let $S$ be an $X$-generated inverse disemigroup and $({\bf p},i)$ a marked walk in ${\mathcal G}_X$. Then
$$
\pi_S([\ell({\bf p},i)]_S) = [\ell({\bf p})]_{\Q(S)},
$$
where the label $\ell({\bf p})$ on the right-hand side belongs to $(X\cup X^{-1})^+$.
\end{lemma}

\begin{proposition} The inverse disemigroup $\Dis(X)$ is $X$-generated via the assignment map $\iota\colon X\to \Dis(X)$, given by $x\mapsto (\Gamma_x, x, (1,x,x))$.
\end{proposition}

\begin{proof}
Consider any $(\Gamma,g,e)\in\Dis(X)$. Since the pairs $(\Gamma_x,x)$, $x\in X$, generate $\Inv(X)$ as an inverse semigroup, there is a word $w=x_1^{\varepsilon_1}\cdots x_n^{\varepsilon_n}\in (X\cup X^{-1})^+$,
where $\varepsilon_j\in\{\pm 1\}$, such that $[w]_{\Inv(X)} = (\Gamma,g)$. Put $g_0=1$ and $g_j=x_1^{\varepsilon_1}\cdots x_j^{\varepsilon_j}$ in $FG(X)$ for $1\leq j\leq n$. By \eqref{eq:product2}, $\Gamma$ is the union of
the single-edge subgraphs spanned by $(g_{j-1},x_j^{\varepsilon_j},g_j)$. Let $i$ be such that $(g_{i-1}, x_i^{\varepsilon_i},g_i)$ coincides with $e$ or with $e^{-1}$. Setting $a_j=\iota(x_j)$, we obtain
$$
a_1^{\varepsilon_1}\cop\cdots\cop a_i^{\varepsilon_i}
\bop\cdots\bop a_n^{\varepsilon_n}=(\Gamma,g,e),
$$
which finishes the proof. 
\end{proof}

We arrive at a crucial step of the construction of the geometric model of the free inverse disemigroup $FID(X)$.
Recall that two walks in ${\mathcal G}_X$ starting at the origin represent the same element of $FIS(X)$ if and only if they are
coterminal and span the same graph. Of course, a walk in ${\mathcal G}_X$ can traverse an edge $e$ several times and in
both directions, so there may be more than one occurrence of $e$ or $e^{-1}$ to choose from when marking the walk. The following result shows that two coterminal marked walks starting at the origin and spanning the same graph represent
the same element of $FID(X)$ provided they have the same positive edge $e$ marked, regardless of the positions at which
the marked occurrences of $e$ or $e^{-1}$ appear in these walks.

\begin{proposition}\label{prop:free_crucial}
Let $S$ be an $X$-generated inverse disemigroup and $g\in FG(X)$. Let, further, $(\Gamma, e)\in \widetilde{X}$ and $({\bf p},i)$ and $({\bf q},j)$ be two arbitrary marked spanning $1$--$g$ walks  in $(\Gamma, e)$. Then the labels $\ell({\bf p},i)$ and $\ell({\bf q},j)$ have the same value in $S$.
\end{proposition}

\begin{proof}
We first consider the case when both the $i$th edge of ${\bf p}$ and the $j$th edge of ${\bf q}$ are positive, and thus coincide with $e$. We write this in the form \eqref{eq:walk} as
\begin{equation}\label{eq:write11}
({\bf p},i) = {\bf a} \,\widehat{e}\,{\bf b} \quad {\text{and}} \quad ({\bf q},j) = {\bf c}\,\widehat{e}\,{\bf d},
\end{equation}
where ${\bf a}$ and ${\bf c}$ are $1$--$\alpha(e)$ walks and ${\bf b}$ and ${\bf d}$ are $\beta(e)$--$g$ walks (possibly empty).
Here and below, an empty prefix or suffix has the empty word as its label, with value $1$ in $Q(S)^1$.
Evaluating $\ell({\bf a} \,\widehat{e}\,{\bf b})$ in $S$ and denoting $t=[\ell({\bf a} \,\widehat{e}\,{\bf b})]_S$, we have:
$$
t=(t\cop t^{-1}\cop t) \bop t^{-1}\bop t,
$$
so that
$$
[\ell({\bf a} \,\widehat{e}\,{\bf b})]_S=
[\ell(
{\bf p}{\bf p}^{-1}{\bf a}\, \widehat{e}\, {\bf b}{\bf p}^{-1}{\bf p})]_S.
$$
Note that the  walks ${\bf a'}={\bf p}{\bf p}^{-1}{\bf a}$ and ${\bf b'}={\bf b}{\bf p}^{-1}{\bf p}$ span $\Gamma$. Applying the same argument to $({\bf q},j)$, we can suppose that all the walks ${\bf a}, {\bf b}, {\bf c}$ and ${\bf d}$ in \eqref{eq:write11} are spanning in $\Gamma$.

Evaluating the labels of $({\bf p},i)$ and $({\bf q},j)$ in $S$ and invoking the actions of $\Q(S)^1$ on $S$ of Section \ref{subs:actions}, we write:
$$
[\ell({\bf a} \,\widehat{e}\,{\bf b})]_S = [\ell({\bf a})]_{\Q(S)^1} \cdot [\ell(e)]_S \cdot [\ell({\bf b})]_{\Q(S)^1},
$$
$$
[\ell({\bf c} \,\widehat{e}\,{\bf d})]_S = [\ell({\bf c})]_{\Q(S)^1} \cdot [\ell(e)]_S \cdot [\ell({\bf d})]_{\Q(S)^1}.
$$
Since ${\bf a}$ and ${\bf c}$ are coterminal spanning walks in $\Gamma$, the universal property of the geometric model $\Inv(X)$ of the free inverse semigroup $FIS(X)$ implies that
$[\ell({\bf a})]_{\Q(S)^1} = [\ell({\bf  c})]_{\Q(S)^1}$. Similarly, we have $[\ell({\bf b})]_{\Q(S)^1} = [\ell({\bf d})]_{\Q(S)^1}$.  Therefore,
$[\ell({\bf a} \,\widehat{e}\,{\bf b})]_S = [\ell({\bf c} \,\widehat{e}\,{\bf d})]_S$, as desired. 

Consider now the case where the $i$th edge of ${\bf p}$ is $e^{-1}$. We can then write:
$$
({\bf p},i) = {\bf a} \, \widehat{e}^{\,-1} \, {\bf b}. 
$$
Denoting 
$x= [\ell({\bf a})]_{\Q(S)^1}$, $y=[\ell(e)]_S$ and $z=[\ell({\bf b})]_{\Q(S)^1}$, we write the value of the label of the marked walk $({\bf p},i)$ in $S$ as:
$$
x\cdot  y^{-1} \cdot z= x\cdot (y^{-1}\cop y\bop y^{-1})\cdot z,
$$
which rewrites to
$$
(x\pi_S(y)^{-1}) \cdot y \cdot (\pi_S(y)^{-1}z).
$$
The latter expression is the value in $S$ of the marked walk
$$
{\bf a}e^{-1}\,\widehat{e}\, e^{-1}{\bf b}.
$$
Replacing ${\bf a} \, \widehat{e}^{\,-1} \, {\bf b}$ with ${\bf a}e^{-1}\,\widehat{e}\, e^{-1}{\bf b}$, we preserve the value of its label in $S$ and obtain a marked walk in $(\Gamma,e)$ with the marked occurrence of the positive edge $e$. We  treat the marked occurrence of $e^{-1}$ in $({\bf q},j)$ similarly, if necessary.  This completes the proof.
\end{proof}

\begin{theorem}\label{thm:fid}
The $X$-generated inverse disemigroup $(\Dis(X);\bop, \cop, ^{-1})$ is canonically isomorphic to the free $X$-generated inverse disemigroup $FID(X)$.
\end{theorem}

\begin{proof}
We prove that $\Dis(X)$ has the universal property of the free $X$-generated object
in the variety of inverse disemigroups. Let $S$ be an $X$-generated inverse disemigroup via the assignment map $\iota_S\colon X\to S$. Then $\iota_S$ extends to the $(\bop,\cop,^{-1})$-morphism
$$
FD(X\cup X^{-1}) \to S.
$$
Due to Proposition \ref{prop:free_crucial}, this map factors through $\Dis(X)$, that is, there is a unique canonical $(\bop,\cop, ^{-1})$-morphism
$$
\Dis(X)\to S.
$$
Hence $\Dis(X)$ has the desired universal property. Since the universal object is unique up to canonical isomorphism, this completes the proof.
\end{proof}

\begin{remark}
One can readily translate the model $\Dis(X)$ of $FID(X)$ to the model based on birooted Munn trees \cite{Munn74}, which have at least one edge, with one positive edge marked.
\end{remark}

\subsection{The free generalized digroup}
We now use the construction of the previous subsection to obtain a geometric model of the free $X$-generated
generalized digroup $FGD(X)$. We aim to describe the minimum congruence $\tau$ on $FID(X)$
such that the quotient $FID(X)/\tau$ is a generalized digroup, or, equivalently, satisfies identities~\eqref{eq:o12a} from Theorem~\ref{thm:generalized1}. The quotient of $FID(X)$ by this congruence is thus isomorphic to $FGD(X)$. 

Let $\tau$ be any congruence on $\Dis(X)$ such that $\mathrm{Dis}(X)/\tau$ is a generalized digroup. Consider
$A=(\Gamma,g,e)\in \Dis(X)$ and a subgraph $\Delta\in {\mathcal X}$ such that $g\in V(\Delta)$ and $e\in E_{+}(\Delta)$. Then for 
$U=(\Gamma\cup\Delta,1,e)$ and $B=(\Delta,g,e)$ we have that $U\bop U^{-1}=U$ and $U\cop A=(\Gamma\cup\Delta,g,e)=U\cop B$, which shows that $A \mathrel{\tau} B$. On the other hand, it is easy to check that the relation $\tau_{gd}$, given by
$$
(\Gamma,g,e) \mathrel{\tau_{gd}} (\Delta, h,f) \Longleftrightarrow  (g,e) = (h,f),
$$
is a congruence on $\Dis(X)$ such that the quotient $\Dis(X)/\tau_{gd}$ satisfies \eqref{eq:o12a}.
The argument above shows that $\tau_{gd}$ is the minimum congruence $\tau$ on $\Dis(X)$ such that $\Dis(X)/\tau$ is a generalized digroup. 
Denote
$$
\GDigr(X) = \{(g,e)\colon g\in FG(X), e \in E_+({\mathcal G}_X)\}.
$$
Defining the operations on $\GDigr(X)$ by
\begin{align*}
(g, e)  \bop (h, f) & = (gh, e),\\
(g, e)  \cop (h, f) & = (gh, gf),\\
(g, e)^{-1} & = (g^{-1},g^{-1}e),
\end{align*}
we ensure that the map
\begin{equation}\label{eq:forget1}
\Dis(X)\to \GDigr(X), \quad
(\Gamma,g,e) \mapsto (g,e),
\end{equation}
is a surjective $(\bop,\cop,^{-1})$-morphism with kernel $\tau_{gd}$. Geometrically, this map forgets  the graph $\Gamma$ in the triple $(\Gamma,g,e)\in \Dis(X)$. It is routine to see that the bar-units of $\GDigr(X)$ are precisely the pairs $(1,e)$ where $e\in E_+({\mathcal G}_X)$. We have thus proved the following.

\begin{theorem}\label{thm:fgd}
The generalized digroup $\GDigr(X)$ is $X$-generated via the map
$x\mapsto(x,(1,x,x))$ and is canonically isomorphic to $FGD(X)$.
\end{theorem}

This result provides a geometric interpretation and a new proof of  
 \cite[Proposition~4 and Theorem~7]{RSV19}.

 \begin{remark} 
 Similarly to \eqref{eq:forget1},  the map
 $\Dis(X) \to \Inv(X)$, $(\Gamma, g,e)\mapsto (\Gamma, g)$,
 which forgets the marked edge $e$, provides a  geometric realization of the canonical quotient map $FID(X)\to FIS(X)$. We also have the canonical quotient maps $\Inv(X)\to FG(X)$ and $\GDigr(X)\to FG(X)$, given by $(\Gamma, g)\mapsto g$ and $(g,e)\mapsto g$, respectively. These maps are illustrated below.
 $$
\begin{tikzcd}[row sep=1.5em, column sep=small]
& \Dis(X) \arrow[dl, two heads] \arrow[dr, two heads] & \\
 \Inv(X) \arrow[dr, two heads] & & \GDigr(X) \arrow[dl, two heads] \\
 & FG(X) &
\end{tikzcd}
\qquad \quad
\begin{tikzcd}[row sep=1.5em, column sep=small]
& (\Gamma,g,e) \arrow[dl, mapsto] \arrow[dr, mapsto] & \\
(\Gamma,g) \arrow[dr, mapsto] & & (g,e) \arrow[dl, mapsto] \\
& g &
\end{tikzcd}
$$
\end{remark}

\section{\'Etale actions of an inverse semigroup via inverse disemigroups}\label{s:classifying}
In this section we show that inverse disemigroups provide an algebraic description of left (or right) \'etale actions of inverse semigroups. We prove this by relating inverse disemigroups with right generalized inverse $*$-semigroups from the work by Lawson and the author~ \cite{KL15}.

\subsection{Right generalized inverse $*$-semigroups} \label{subs:star_sem}
\label{subs:prelim2}
Recall that a {\em band} is a semigroup in which every element is idempotent. A band is called {\em right normal} if it satisfies the identity $efg=feg$, and {\em left normal} if it satisfies the identity $efg=egf$. A regular semigroup is called a {\em right} (respectively, {\em left}) {\em generalized inverse semigroup} if its idempotents form a right (respectively, left) normal band. Since right normal bands can be viewed as presheaves of sets over semilattices,  right generalized inverse semigroups can be constructed from inverse semigroups and presheaves of sets over their idempotents, see~\cite{KL14}. 

The following definition is taken from \cite{KL15}, where it contains an additional requirement $e^*=e$ for all $e\in E(T)$. We omit this requirement as it follows from the rest of the axioms, see \cite[Lemma 2.1(5)]{KL15}.

\begin{definition} (Right generalized inverse $*$-semigroups) A {\em right generalized inverse $*$-semigroup} is a right generalized
inverse semigroup $T$ equipped with a unary operation $a\mapsto a^*$ such that, for all $a,b\in T$,
\begin{enumerate}
\item[(I1)] $(a^*)^*=a$,
\item[(I2)] $a^*\in V(a)$,
\item[(I3)] $(ab)^*=b^*(abb^*)^*$.
\end{enumerate}
\end{definition}

Left generalized inverse $*$-semigroups are defined dually. A morphism of right (or left) generalized inverse $*$-semigroups is required to preserve the $*$-operation.\footnote{Related notions of left and right involutive semigroups have recently appeared in the work by Berger and Funk \cite{BF26}.}

We will make use of the following lemma.

\begin{lemma}\label{lem:useful1}
Let $T$ be a right generalized inverse $*$-semigroup. If $a\in T$ and
$e,f\in E(T)$, then
$$
e(af)^*=(aef)^*.
$$
\end{lemma}

\begin{proof}
We prove the equivalent identity $(e(af)^*)^* = aef$. Applying (I3) and (I1), the left-hand side rewrites to
\begin{equation}\label{eq:calc1}
(af)(e(af)^*(af))^*.
\end{equation}
Since $E(T)$ is a band, $e(af)^*(af)$ is an idempotent, so  $(e(af)^*(af))^* = e(af)^*(af)$. Hence, using the right normality of $E(T)$,
\eqref{eq:calc1} rewrites to
$$
(af)e(af)^*(af)=(af)e(af)^*(af)f
=(af)(af)^*(af)ef=afef=aef,
$$
as desired.
\end{proof}

We will also use the fact that, if $\gamma$ is the minimum inverse congruence on a right generalized inverse semigroup
$T$, then the quotient map $p\colon T\to T/\gamma$ is injective on $Te$ for every $e\in E(T)$,
see \cite[Lemma~2.1(1)]{KL15}.

\subsection{Inverse disemigroups and genera\-lized inver\-se $*$-semi\-groups}
In this subsection, we  show that inverse disemigroups
are the appropriate left--right symmetric algebraic objects bridging
right and left generalized inverse $*$-semigroups.

\begin{proposition}\label{prop:dis24n}
Let $(D;\bop,\cop,^{-1})$ be an inverse disemigroup. Then $(D;\cop,{}^{-1})$ is a right generalized inverse $*$-semigroup and $(D;\bop,{}^{-1})$ is a left generalized inverse $*$-semigroup.
\end{proposition}

\begin{proof}
We prove that $(D;\cop,{}^{-1})$ is a right generalized inverse $*$-semigroup. The second statement is dual.

The semigroup $(D;\cop)$ is clearly regular and its idempotents are precisely the elements of $E(D)$ (see Proposition \ref{prop:reg_id}). Since $\Q(D)$ is an inverse semigroup, Proposition~\ref{prop:reg2} implies that $E(D)$ is closed under $\cop$. Let $e,f,h\in E(D)$. Applying (D2) and Theorem~\ref{thm:idem_commute}, we have
$$
(e\cop f)\cop h=(e\bop f)\cop h=(f\cop e)\cop h.
$$ 
Thus $(D;\cop)$ is a right generalized inverse semigroup. Since (I1) and (I2) clearly hold, we are left to verify (I3). Applying \eqref{eq:diinv} and \eqref{eq:inv1},
we write
$$
(a\cop b\cop b^{-1})^{-1}=b\bop b^{-1}\bop a^{-1}=b\cop b^{-1}\bop a^{-1}.
$$
Therefore,
$$
b^{-1}\cop(a\cop b\cop b^{-1})^{-1}=b^{-1}\cop(b\cop b^{-1}\bop a^{-1})=b^{-1}\bop a^{-1},
$$
which, in view of \eqref{eq:diinv}, rewrites to $(a\cop b)^{-1}$, so that (I3) holds, as desired.
\end{proof}

We now pass from a right generalized inverse $*$-semigroup to an inverse disemigroup.

\begin{proposition}\label{prop:dis24n1}
Let $(T;\cop,{}^*)$ be a right generalized inverse $*$-semigroup. Put
$$
a\bop b=(b^*\cop a^*)^*.
$$
Then $(T;\bop,\cop,{}^*)$ is an inverse disemigroup.
\end{proposition}

\begin{proof}
The associativity of $\cop$ and (I1) imply that $\bop$ is associative. We verify (D1) and (D3).  (D2) is proved similarly to (D1).

Let $p\colon T\to T/\gamma$ be the quotient morphism and $a,b,c\in T$. Since $p$ is a $*$-morphism and $\bop$ is defined by a
$(\cop,{}^*)$-term, we have $p(b\bop c)=p(b\cop c)$.  By \cite[Lemma~2.1(1)]{KL15}, $p$ is injective on $T\cop a^*=T\cop(a\cop a^*)$, so we have
$$
(b\bop c)^*\cop a^*=(b\cop c)^*\cop a^*.
$$
Applying to this equality the operation $*$, we obtain $a\bop (b\bop c) = a\bop (b\cop c)$, so (D1) holds.

To verify (D3), put $e=(a\cop b)^*\cop(a\cop b)$ and $f=b^*\cop b$. Observe that $e\cop f=e$. We have:
$$
\begin{aligned}
(a\cop b)\bop c
&=(c^*\cop(a\cop b)^*)^*
&\qquad&\text{by the definition of $\bop$}\\
&=a\cop b\cop(c^*\cop e)^*
&&\text{by (I3) and (I1)}\\
&=a\cop b\cop e\cop(c^*\cop f)^*
&&\text{by Lemma~\ref{lem:useful1}}\\
&=a\cop b\cop(c^*\cop f)^*
&&\text{by (I2)}\\
&=a\cop(c^*\cop b^*)^*
&&\text{by (I3) and (I1)}\\
&=a\cop(b\bop c)
&&\text{by the definition of $\bop$}.
\end{aligned}
$$

We show that $T$ is regular.  Let $a\in T$. Then $a^*\in V_{\cop}(a)$ and, in view of (I1) and the definition of $\bop$,
also $a^*\in V_{\bop}(a)$. Thus $a^*\in V(a)$, so that $T$ is regular. Since $a\cop a^*$ is a $\cop$-idempotent, we have $a\bop a^*=(a\cop a^*)^*=a\cop a^*$. Hence $a^*\in V^s(a)$ by Lemma~\ref{lem:inv30}.

Let $e,f\in E(T)$. Since the idempotents of $(T;\cop)$ are closed with respect to the multiplication and $h^*=h$ for all $h\in E(T)$, we have:
$$
e\bop f=(f^*\cop e^*)^*=(f\cop e)^*=f\cop e.
$$
By Theorem~\ref{thm:idem_commute}, $T$ is inverse.
\end{proof}

The constructions of Propositions~\ref{prop:dis24n} and~\ref{prop:dis24n1} are mutually inverse. Indeed, adjoining $\bop$ to $(T;\cop, ^*)$ and then forgetting it keeps $(T;\cop, ^*)$ unchanged. Conversely, for an inverse disemigroup $(T;\bop,\cop,^*)$ and $a,b\in T$ we have $a\bop b=(b^*\cop a^*)^*$, so the original operation $\bop$ is recovered from the right generalized inverse $*$-semigroup $(T;\cop, ^*)$. Combining this with the dual argument, we obtain the following statement.

\begin{corollary}\label{cor:term_eqv}
Right generalized inverse $*$-semigroups form a variety of algebras of the signature $(\cop, ^*)$, and left generalized inverse $*$-semigroups form a variety of algebras of the signature $(\bop,^*)$. Each of these varieties is term equivalent to the variety of inverse disemigroups in the signature $(\bop,\cop,^*)$. 
\end{corollary}

A basis of identities of the variety of right generalized inverse $*$-semigroups can be obtained from the identities defining the variety of inverse disemigroups by expressing the $\bop$-operation via $\cop$ and $^*$. Since term equivalent varieties have isomorphic categories of algebras, we also have the following.

\begin{corollary}\label{cor:isom_cat}
The following categories are pairwise isomorphic:
\begin{enumerate}
\item the category of inverse disemigroups;
\item the category of right generalized inverse $*$-semigroups;
\item the category of left generalized inverse $*$-semigroups.
\end{enumerate}
\end{corollary}

We now specialize the correspondence between inverse disemigroups and right generalized inverse $*$-semigroups to the case where the inverse disemigroup is a generalized digroup.

Recall that a semigroup $T$ is called a {\em right group} if for all $a,b\in T$ there is a unique $x\in T$
such that $ax=b$. If a right group is equipped with a unary operation $*$ satisfying (I1)--(I3), we call it a {\em right
$*$-group}. Left groups and left $*$-groups are defined dually. It is easy to see that right $*$-groups form a subvariety of the variety of right generalized inverse $*$-semigroups, determined by the identity $xx^*y=y$.

Let $(T;\bop,\cop, \, ^*)$ be a generalized digroup. Since $\Q(T)$ is a group, the right generalized inverse $*$-semigroup $(T;\cop,\, ^*)$ and the left generalized inverse $*$-semigroup $(T;\bop,\, ^*)$ are a right $*$-group and a left $*$-group, respectively (cf. \cite[Proposition~1.7(1)]{AS26}). Conversely, if $(T;\cop,\, ^*)$ is a right $*$-group then the inverse disemigroup $(T;\bop,\cop,\, ^*)$ of Proposition \ref{prop:dis24n1} is a generalized digroup. This leads to the following.

\begin{corollary}
The varieties of right $*$-groups, left $*$-groups and generalized digroups are pairwise term equivalent.
\end{corollary}

\subsection{The classifying topos of an inverse semigroup via inverse disemigroups}\label{subs:classifying_topos}
Here we apply the results of the previous subsection to provide a new characterization, involving inverse disemigroups, of the classifying topos of an inverse semigroup.

We start by recalling the following definitions from \cite{FSteinberg11,Steinberg11}.
 
A {\em left \'etale action} of an inverse semigroup $S$ on a set $X$ consists of a left action $(s,x)\mapsto s\cdot x$ and a map $p:X\to E(S)$ called the {\em structure map} such that $p(x)\cdot x=x$ and $p(s\cdot x)=sp(x)s^{-1}$ for all $x\in X$ and
$s\in S$.  A {\em morphism} from $(S,X,p)$ to $(S,Y,q)$ is an $S$-equivariant map $f:X\to Y$ such that
$qf=p$. 

{\em Right \'etale actions} of $S$ are
defined dually. The inversion operation of $S$ induces an isomorphism between the categories of left and right \'etale actions of $S$, see Steinberg \cite{Steinberg11}.

\begin{definition} (The classifying topos of an inverse semigroup) The category of left \'etale actions of an inverse semigroup $S$ is known as the {\em classifying topos} of   $S$ and is denoted by ${\mathcal B}(S)$. 
\end{definition}

We recall the description of left \'etale actions of inverse semigroups from
\cite{KL15}.

A morphism $p:T\to S$ from a right generalized inverse $*$-semigroup $T$ to an inverse semigroup $S$ is called {\em \'etale} if for all $e\in E(T)$ the map
$$
p|_{Te}:Te\rightarrow Sp(e)
$$
is bijective. This is equivalent to requiring that  for any $e\in E(T)$ and $s\in Sp(e)$ there is a unique $t\in T$ such that
$te=t$ and $p(t)=s$. We say that $T$ is {\em \'etale} over $S$ if there is an \'etale morphism $p\colon T\to S$.

For an inverse semigroup $S$ let $\mathsf{RG}^*_{\mathrm{et}}(S)$ be the category of right generalized inverse $*$-semigroups \'etale over $S$, whose objects are  \'etale morphisms $p\colon T\to S$, and whose morphisms from $(T,p)$ to $(T',p')$ are  $(\cdot, *)$-morphisms $f\colon T\to T'$ satisfying $p'f=p$. To provide a counterpart for the empty \'etale action of an inverse semigroup $S$, we allow the empty right generalized inverse $*$-semigroup $T$ \'etale over $S$.
The category $\mathsf{RG}^*_{\mathrm{et}}(S)$ is equivalent to the classifying topos ${\mathcal B}(S)$ of $S$, see \cite[Theorem~1.1]{KL15}.

Let now $T$ be an inverse disemigroup and $S$ an inverse semigroup, viewed as an undirected disemigroup. A morphism $p:T\to S$ will be called \emph{\'etale} if, for every $e\in E(T)$, the map
$$
p|_{T\cop e}:T\cop e\rightarrow Sp(e)
$$
is bijective. If there is an \'etale morphism $p\colon T\to S$, we say that $T$ is {\em \'etale over} $S$.

For an inverse semigroup $S$ we define the category $\mathsf{ID}_{\mathrm{et}}(S)$  of {\em inverse disemigroups \'etale over} $S$ whose objects are \'etale morphisms $p:T\to S$ and whose morphisms from $(T,p)$
to $(T',p')$ are $(\bop,\cop,^{-1})$-morphisms $f:T\to T'$ such that $p'f=p$. Following the convention adopted for $\mathsf{RG}^*_{\mathrm{et}}(S)$, we also allow the empty inverse disemigroup \'etale over $S$
in $\mathsf{ID}_{\mathrm{et}}(S)$.

\begin{proposition}\label{prop:etale-categories}
Let $S$ be an inverse semigroup. Then the categories
$\mathsf{ID}_{\mathrm{et}}(S)$ and $\mathsf{RG}^{*}_{\mathrm{et}}(S)$
are isomorphic.
\end{proposition}

\begin{proof} The statement essentially follows from Propositions~\ref{prop:dis24n} and~\ref{prop:dis24n1}. Indeed,  $p\colon T\to S$ is an \'etale morphism from an inverse disemigroup $(T;\bop,\cop,^*)$  to $S$ if and only if it is an  \'etale morphism from the right generalized inverse $*$-semigroup $(T;\cop, ^*)$ to $S$. 
\end{proof}

\begin{corollary}\label{cor:topos}
The classifying topos ${\mathcal B}(S)$ of an inverse semigroup $S$ is equivalent to the category $\mathsf{ID}_{\mathrm{et}}(S)$ of inverse disemigroups \'etale over $S$.   
\end{corollary}

\begin{remark}
To an inverse disemigroup $S$ we can associate the {\em underlying groupoid}~${\mathcal U}S$, extending the familiar notion
of the underlying groupoid of an inverse semigroup. The objects of ${\mathcal U}S$ are the idempotents of $S$
and its arrows are the triples $(\ran(s), s,\dom(s))$ where $s$ runs through $S$, with $(\ran(s), s,\dom(s))$ being an arrow  from $\dom(s)$ to $\ran(s)$. The groupoid product $(\ran(s), s,\dom(s))\circ (\ran(t), t,\dom(t))$ is defined whenever
$\dom(s)=\ran(t)$ and equals $(\ran(s), s\bop t,\dom(t)) = (\ran(s), s\cop t,\dom(t))$. The identity arrow at $e\in E(S)$ is $(e,e,e)$ and the inverse arrow of $(\ran(s),s,\dom(s))$ is $(\dom(s),s^{-1},\ran(s))$.

The groupoid ${\mathcal U}S$ is canonically isomorphic to the transformation groupoid of the left \'etale action
of $\Q(S)$ on $E(S)$ associated with the \'etale morphism $\pi\colon S\to\Q(S)$.
\end{remark}

Recall that inverse semigroups $S$ and $T$ are called \emph{Morita equivalent} if their classifying toposes
$\mathcal B(S)$ and $\mathcal B(T)$ are equivalent categories. Several equivalent characterizations of Morita equivalence of inverse semigroups can be found in \cite{FLS11}.

We conclude the paper with the characterization of Morita equivalence of inverse semigroups in terms of inverse disemigroups which follows from Corollary \ref{cor:topos}.

\begin{corollary}\label{cor:morita}
Inverse semigroups $S$ and $T$ are Morita equivalent if and only if the categories $\mathsf{ID}_{\mathrm{et}}(S)$
and $\mathsf{ID}_{\mathrm{et}}(T)$ are equivalent.
\end{corollary}

\subsection*{Declaration of AI use} 
ChatGPT (OpenAI) was used during the revision of a draft of this manuscript for obtaining suggestions on improving the presentation and for finding references.
\small
\def\bibspacing{-2pt}

\end{document}